\documentclass[mathpazo]{preprint}

\let\PreprintSavedClass\documentclass
\RenewDocumentCommand{\documentclass}{o m o}{\let\documentclass\PreprintSavedClass}
\documentclass[mathpazo]{csiam-tls}
\renewcommand\thisnumber{x}
\renewcommand\thisyear {20xx}
\renewcommand\thismonth{xx}
\renewcommand\thisvolume{x}

\newcommand{\Pcal}{\mathcal{P}}

\newcommand{\KL}{\operatorname{KL}}
\newcommand{\OT}{\operatorname{OT}}
\newcommand{\SB}{\operatorname{SB}}
\newcommand{\UOT}{\operatorname{UOT}}
\newcommand{\RUOT}{\operatorname{RUOT}}
\newcommand{\WFR}{\operatorname{WFR}}
\newcommand{\dd}{\,\mathrm{d}}

\begin{document}

\title[Simulation-Free Transport Solvers]
{Building Simulation-Free Solvers for Optimal Transport Based Single-Cell Dynamics: A Tutorial Review}

\author[J.~Ying et~al.]
{Junda Ying\affil{1}, Lei Zhang\affil{1,3,4,6,7}\comma\corrauth and
Peijie Zhou\affil{2,3,4,5}}

\address{
\affilnum{1}\ Beijing International Center for Mathematical Research, Peking University.
\affilnum{2}\ National Engineering Laboratory for Big Data Analysis and Applications, Beijing.
\affilnum{3}\ Center for Quantitative Biology, Peking University.
\affilnum{4}\ Center for Machine Learning Research, Peking University.
\affilnum{5}\ AI for Science Institute, Beijing.
\affilnum{6}\ School of Mathematical Sciences, Peking University.
\affilnum{7}\ Institute for Artificial Intelligence, Peking University.
}

\email{
{\tt zhangl@math.pku.edu.cn}
}

\begin{abstract}
Time-resolved single-cell assays provide unpaired population snapshots instead of longitudinal observations of individual cells. Reconstructing continuous dynamics from these marginals is therefore an underdetermined inverse problem, for which optimal transport, Schr\"odinger bridges, unbalanced transport, and branching models provide principled variational priors. Their direct numerical solution, however, often relies on iterative bridge fitting or repeated neural ODE/SDE simulation. This tutorial review asks how such transport models can instead be converted into flow matching based simulation-free solvers. We organize this construction around two central design choices: an endpoint coupling or semi-coupling, which determines how endpoint mass is associated, and a tractable conditional path, which specifies how each associated endpoint pair moves, diffuses, or changes mass between observations. Marginalization theorems then convert these elementary dynamics into population-level velocity, score, and growth rate, which can be learned by direct regression. This viewpoint decomposes the intractable population-level dynamics into tractable static endpoint coupling and elementary conditional dynamics. We show how optimal transport coupling combined with displacement paths recovers dynamic optimal transport, while entropic coupling combined with Brownian bridges recovers Schr\"odinger bridge dynamics. We then trace a progression of unbalanced methods, from endpoint-level mass relaxation and prescribed velocity--growth paths to geometry-consistent Wasserstein--Fisher--Rao matching, more general dynamic unbalanced optimal transport, and stochastic branching approximations. We further briefly discuss extensions involving simulation-free inference, multiple marginals, learning latent representations, contextual couplings, and population-dependent dynamics. Flow matching is a solution strategy to transport dynamics. Its marginalization and regression principles can be flexibly designed, but the resulting dynamics solve the intended variational problem only when the coupling and conditional paths are jointly compatible with the problem.
\end{abstract}


\maketitle

\section{Introduction}
\label{sec:introduction}

Classical single-cell trajectory inference was developed mainly for single-snapshot data. Pseudotime methods order cells along a latent developmental manifold or graph \cite{Trapnell2014Monocle,Haghverdi2016DPT,Qiu2017Monocle2, Street2018Slingshot,Wolf2019PAGA,Setty2019Palantir, Saelens2019Benchmark}, but the resulting ordering does not represent physical time along an observed cell trajectory. RNA velocity instead estimates local directions of transcriptomic change from splicing kinetics \cite{LaManno2018,Bergen2020scVelo}; its extensions can convert these local directions into fate probabilities \cite{Lange2022CellRank} or reconstruct continuous vector fields \cite{dynamo}. These approaches extract dynamical information from a single snapshot, whereas time-resolved assays provide a different type of problem: reconstructing population dynamics from observations collected at known experimental times.

Suppose that cells are observed at times \(t_0<\cdots<t_K\), with
\[
\{x_i^{(k)}\}_{i=1}^{n_k}\sim\rho_{t_k},
\qquad
x_i^{(k)}\in\mathbb{R}^d
\]
where \(d\) is the number of genes or the dimension of latent space. Because sequencing destroys the measured cells, samples at different times are generally unpaired. The observations therefore constrain only a finite collection of population marginals \(\{\rho_{t_k}\}_{k=0}^K\), rather than longitudinal trajectories or genealogical relations of individual cells. Dynamics inference is thus a distributional inverse problem: the goal is to reconstruct a continuous measure-valued path \(\rho_t\) interpolating these observed marginals. Let the underlying space \(\mathcal{X}\subset\mathbb{R}^d.\) In balanced models, \(\rho_t\in\mathcal{P}(\mathcal{X})\) is a probability density. In contrast, unbalanced models use a finite nonnegative measure \(\rho_t\in\mathcal{M}_+(\mathcal{X})\) to account for cell population growth. 

At the cell level, deterministic dynamics are commonly represented by ordinary differential equations, while stochastic differential equations account for biological noise. We write
\begin{equation}
\label{eq:cell dyn}
\dd X_t=v_t(X_t)\dd t+\nu_t\dd W_t,
\end{equation}
where \(v_t\) is the stochastic drift and \(W_t\) is standard Brownian motion. The corresponding population dynamics satisfies
\begin{equation}
\label{eq:FPK}
\partial_t\rho_t+\nabla\cdot(\rho_t v_t)
=
\frac{\nu_t^2}{2}\Delta\rho_t.
\end{equation}
When \(\nu_t=0\), it reduces to the deterministic dynamics. To model proliferation and apoptosis, one may additionally assign a time-dependent mass \(m_t\) to each cell,
\begin{equation}
\label{eq:mass dyn}
\dd\ln m_t=g_t(X_t)\dd t,
\end{equation}
which leads to the Fokker--Planck equation with source
\begin{equation}
\label{eq:FPK with source1}
\partial_t\rho_t+\nabla\cdot(\rho_t v_t)
=
\frac{\nu_t^2}{2}\Delta\rho_t+g_t\rho_t.
\end{equation}
The inference problem is to recover suitable transport, stochastic, and growth fields whose induced population dynamics \eqref{eq:FPK} or \eqref{eq:FPK with source1} interpolate the observed marginals.

A finite set of marginals is compatible with infinitely many continuous dynamics. Optimal transport based models resolve this ambiguity by imposing a variational prior, such as least transport action, proximity to a stochastic reference process, or a penalty on population growth. Static optimal transport provides cross-time endpoint correspondences, while dynamic optimal transport, Schr\"odinger bridges (SB), and unbalanced extensions reconstruct continuous time dynamics \cite{Schiebinger2019,Bunne2024OTPrimer,Lavenant2024Theory}. The main model classes considered in this review can be arranged as
\begin{equation}
\begin{array}{c|cc}
& \text{deterministic dynamics} & \text{stochastic dynamics}\\
\hline
\text{balanced mass}
& \OT & \SB\\
\text{unbalanced mass}
& \text{unbalanced OT }(\UOT)
& \text{regularized UOT }(\RUOT)
\end{array}
\label{eq:model-taxonomy}
\end{equation}

Existing reviews have emphasized the biological interpretation of these models, broad taxonomies of trajectory-inference algorithms, or the role of generative modeling in cellular dynamics \cite{Zhang2026stDGMReview,Richter2026Review}. Our focus is narrower: \textbf{given an OT-, SB-, UOT-, or RUOT-based variational model, how can one construct an efficient flow matching based solver for it?}

Traditional solvers often optimize the population path globally. Schr\"odinger bridges may require iterative forward--backward fitting, whereas Neural ODE or SDE methods repeatedly integrate the current parameterized dynamics and backpropagate through the simulated trajectories \cite{Pavon2021DataDrivenSB,DeBortoli2021,Shi2023DSBM, Pariset2023UDSB,Chen2018NeuralODE,Tong2020TrajectoryNet, Huguet2022MIOFlow,Sha2024TIGON,Zhang2025DeepRUOT, Sun2025VarRUOT}. These approaches are flexible, but repeated trajectory simulation can become expensive for high-dimensional and large-scale single-cell datasets.

Flow matching adopts a different solution strategy \cite{Lipman2023FM,Tong2024OTCFM}. Instead of repeatedly simulating the current global dynamics during training, it decomposes the difficult population-level problem into two comparatively tractable components: static endpoint coupling and conditional paths. An endpoint coupling or semi-coupling determines which endpoint states are associated and how strongly their conditional paths are weighted. A conditional path specifies how each associated pair moves, diffuses, or changes mass. Marginalization theorems then convert these conditional quantities into population-level marginal velocity, score, and growth rate, which can be learned by direct regression. Here, 'simulation-free' refers specifically to avoiding repeated integration of the current neural ODE or SDE during training. To obtain the trajectories given the learned dynamics, it still needs simulation.

\begin{figure}[h]
    \centering
    \includegraphics[width=\linewidth]{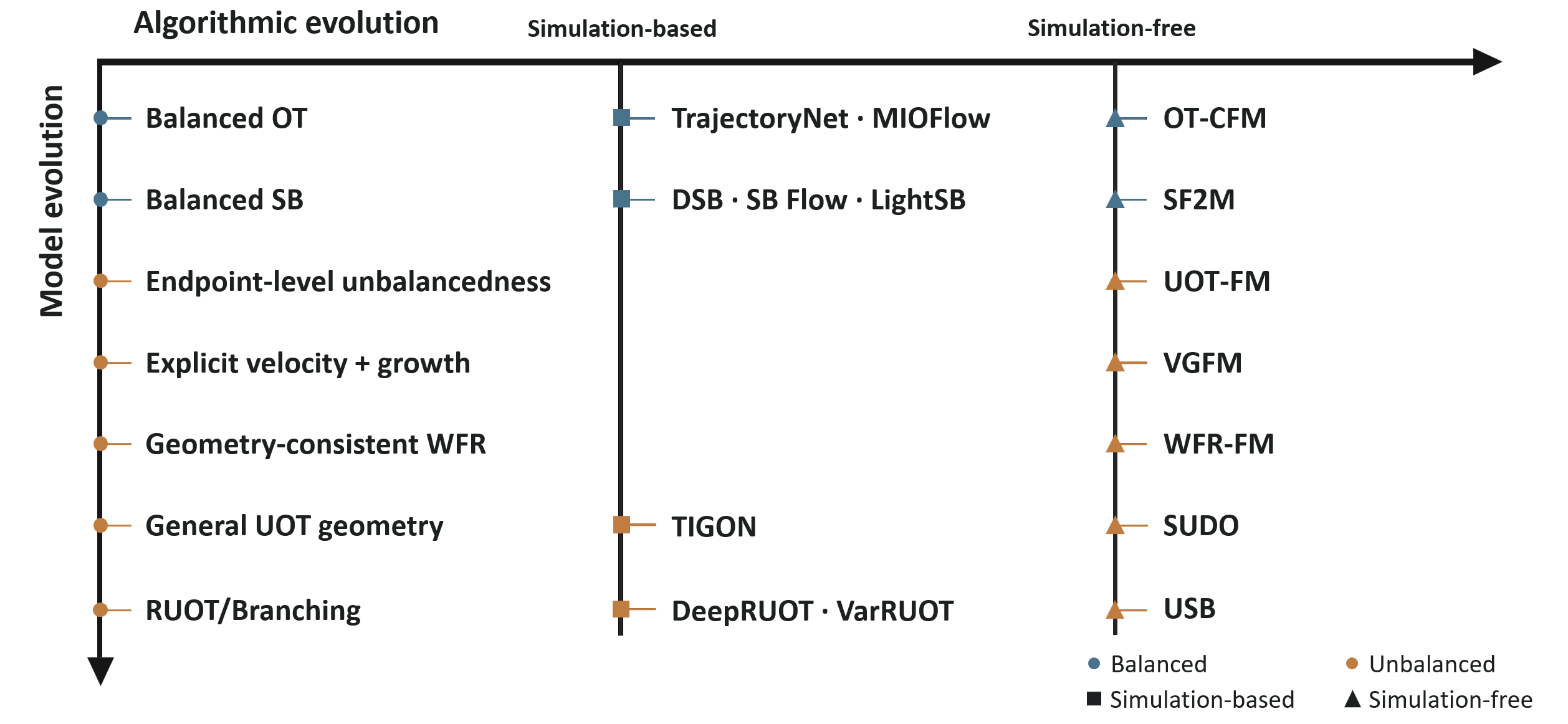}
    \caption{Evolution of solvers for optimal transport based single-cell dynamics inference.}
    \label{fig:evolution}
\end{figure}

This review develops this construction as a tutorial. We first introduce the optimal transport and extensions, as well as the flow matching principles needed later. We then show how compatible choices of coupling and conditional path recover dynamic OT and Schr\"odinger bridges, and examine progressively stronger unbalanced constructions, from endpoint-level mass relaxation to geometry-consistent UOT solvers. Throughout, we distinguish endpoint consistency, explicit growth dynamics, and recovery of the intended variational optimum, and identify which parts of the construction remain approximate in existing methods. We highlight several representative works in this line of development in Figure \ref{fig:evolution} and discuss them in more detail later in the paper.

\section{Mathematical preliminaries for optimal transport}
\label{sec:models}
\subsection{Static OT}
Let $\Pcal(\mathcal{X})$ be the set of all probability densities over \(\mathcal{X}\). For $\mu_0,\mu_1\in\Pcal(\mathcal{X})$, and a cost function \(C:\mathcal{X}\times\mathcal{X}\to\mathbb{R}\), the static optimal transport between \(\mu_0,\mu_1\) is defined as
\begin{equation}
\OT(\mu_0,\mu_1)
=
\inf_{\gamma}
\int_{\mathcal{X}^2}C(x,y)\gamma(x,y)\dd x\dd y,
\label{eq:Kan}
\end{equation}
subject to 
\begin{equation}
\int_{\mathcal{X}}\gamma(x,y)\dd y=\mu_0(x),\quad \int_{\mathcal{X}}\gamma(x,y)\dd x=\mu_1(y).
\end{equation}
The optimization in \eqref{eq:Kan} is known as the Kantorovich form \cite{Kantorovich1958}, where \(\gamma(x,y)\in\Pcal(\mathcal{X}^2)\) is called the coupling. A static OT coupling can establish correspondences between cells observed at two discrete time points. For example, if cells with similar gene-expression profiles are assumed to be more likely temporally related, then \(\gamma(x,y)\) describes the probability that a cell in state \(x\) corresponds to a cell in state \(y\) after a certain period of time \cite{Schiebinger2019}. This type of task is commonly referred to as alignment. Some studies instead employ other static OT variants, such as Gromov–Wasserstein optimal transport (GWOT) and fused Gromov–Wasserstein optimal transport (FGWOT) \cite{Klein2025MOSCOT}, or perform alignment along spatial coordinates rather than across time \cite{3d-ot}. As long as the cost \(C\) can be reasonably defined or designed, static OT provides a principled modeling framework for these tasks.

\subsection{Dynamic OT}
When choosing \(\mathcal{X}\subset\mathbb{R}^d\), and \(C(x,y)=\frac{1}{2}\Vert x-y\Vert^p\) where \(\Vert x-y\Vert\) is the Euclidean distance, the corresponding static OT is also known as the p-Wasserstein distance raised to power p.

\begin{equation}
W^p_p(\mu_0,\mu_1)
=
\inf_{\gamma}
\int_{\mathcal{X}^2}\frac{1}{2}\Vert x-y\Vert^p\gamma(x,y)\dd x\dd y
\end{equation}

Benamou and Brenier proved that these cases have dynamic form \cite{BenamouBrenier2000}
\begin{equation}
W_p^p(\mu_0,\mu_1)
=
\inf_{\rho,v}
\int_0^1\int_{\mathcal{X}}
\frac{1}{2}\|v_t(x)\|^p\rho_t(x)\,\dd x\,\dd t,
\label{eq:bb-p}
\end{equation}
subject to
\begin{equation}
\partial_t\rho_t+\nabla\cdot(\rho_t v_t)=0,
\qquad
\rho_0=\mu_0,\quad \rho_1=\mu_1.
\label{eq:continuity}
\end{equation}

The dynamic formulation \eqref{eq:bb-p}--\eqref{eq:continuity} becomes especially transparent when \(p=2\): it minimizes the total kinetic energy expended during the collective motion of the population.

\begin{equation}
W_2^2(\mu_0,\mu_1)
=
\inf_{\rho,v}
\int_0^1\int_{\mathcal{X}}
\frac{1}{2}\|v_t(x)\|^2\rho_t(x)\,\dd x\,\dd t,
\label{eq:bb}
\end{equation}
subject to
\begin{equation}
\partial_t\rho_t+\nabla\cdot(\rho_t v_t)=0,
\qquad
\rho_0=\mu_0,\quad \rho_1=\mu_1.
\end{equation}

Owing to the kinetic-energy interpretation of \eqref{eq:bb}, this formulation has been widely used to model single-cell dynamics. Methods such as TrajectoryNet and OT-CFM \cite{Tong2020TrajectoryNet,Tong2024OTCFM} solve for the corresponding velocity field \(v\) using NeuralODE or flow matching, and then use the learned dynamics to interpolate unobserved time points, which static OT cannot accomplish in principle.

\subsection{Schr\"odinger bridge}
Dynamic OT assumes that the motion of each individual cell is governed by an ODE and is therefore deterministic. To account for noise in biological systems, we instead seek to model single-cell motion using SDEs. A common stochastic counterpart of dynamic OT is the Schrödinger bridge problem, which specifies a reference stochastic process and seeks, among all stochastic processes connecting \(\mu_0\) and \(\mu_1\), the one that is closest to the reference process.

Mathematically, a Schr\"odinger bridge minimizes
\begin{equation}
\inf_{\mathbb{P}:\mathbb{P}_0=\mu_0,\ \mathbb{P}_1=\mu_1}
\KL(\mathbb{P}\Vert\mathbb{Q}),
\label{eq:sb-path}
\end{equation}
relative to a reference path measure \(\mathbb{Q}\), as written in \eqref{eq:sb-path}
\cite{Leonard2014,Chen2016OTSB}. A usual choice for \(\mathbb{Q}\) is \(\nu\mathbb{W}\), i.e. the standard Brownian motion with diffusion parameter \(\nu\). The resulting Schrödinger bridge is known as diffusion Schrödinger bridge (DSB) \cite{DeBortoli2021,Shi2023DSBM}.  

Following \cite{Leonard2014}, one can disintegrate the KL-divergence into two parts.
\begin{equation}
\label{eq:KL disintegration}
\text{KL}(\mathbb{P} \| \mathbb{Q}) = \text{KL}(\mathbb{P}_{01} \| \mathbb{Q}_{01})+\int\text{KL}(\mathbb{P}^{xy} \| \mathbb{Q}^{xy})\mathbb{P}_{01}(\mathrm{d}x,\mathrm{d}y)
\end{equation}
where \(\mathbb{P}_{01}\), \(\mathbb{Q}_{01}\) are the marginals of \(\mathbb{P}\), \(\mathbb{Q}\) at time \(0,1\), and \(\mathbb{P}^{xy}\), \(\mathbb{Q}^{xy}\) are the conditional process of \(\mathbb{P}\), \(\mathbb{Q}\) given start point \(x\) and end point \(y\). The second term measures the difference of conditional path. It can be minimized to 0 by choosing \(\mathbb{P}^{xy} = \mathbb{Q}^{xy}\). Thus, it is sufficient to only minimize the first term 
\begin{equation}
\label{eq:static SB}
\text{KL}(\mathbb{P}_{01} \| \mathbb{Q}_{01})  
\end{equation}
The endpoint problem \eqref{eq:static SB} is also known as the static Schrödinger bridge. When \(\mathbb{Q}\) is \(\nu\mathbb{W}\) with the same source measure \(\mu_0\), it reduces to a regularized OT (ROT) problem. 
\begin{equation}
\begin{aligned}
&\text{KL}(\mathbb{P}_{01} \| \mathbb{Q}_{01})=\frac{1}{2\nu^2}\int\|x-y\|^2\mathbb{P}_{01}(\mathrm{d}x,\mathrm{d}y)+\text{KL}(\mathbb{P}_{01} \| \mu_0\otimes\mu_1)+C_{\nu}   
\end{aligned}
\end{equation}
Let \(\pi^{\star}_{\nu^2}\) be the optimal coupling  of the ROT problem
\begin{equation}
\begin{aligned}
\min_{\pi}\int\frac{1}{2}\|x-y\|^2\pi(x,y)\dd x\dd y+\nu^2\text{KL}(\pi\| \mu_0\otimes\mu_1),\label{eq:KL-ROT}  
\end{aligned}
\end{equation}
the SB solution \(\mathbb{P}^{\star}\) is then obtained by integrating the conditional paths, which are Brownian bridges in this case
\begin{equation}
\label{eq:SB integral}
\mathbb{P}^{\star}=\int(\nu\mathbb{W})^{xy}
\pi^{\star}_{\nu^2}(x,y)\dd x\dd y.
\end{equation}

When \(\nu\to0\), one can also show that \(\pi_{\nu^2}^*\) reduces to the OT coupling between \(\mu_0,\mu_1\). That is also the reason why SB can be viewed as a stochastic version of OT. Intuitively, when \(\nu\to0\), then Brownian bridge \(\nu\mathbb{W}\) reduces to linear interpolation, and (\ref{eq:SB integral}) implies that dynamic OT can be achieved by averaging conditional paths (which are linear motion with constant velocity) over the static OT coupling.

The correspondence is not limited to the static formulation. From a dynamic perspective, the diffusion Schrödinger bridge problem can also be reformulated as a dynamic ROT problem. Let the reference process be a Brownian motion \(\nu\mathbb{W}\), then the target process \(\mathbb{P}\) must be governed by an SDE \(\dd x_t=v_t(x_t)\dd t+\nu\dd W_t\) where the velocity field \(v_t\) is the solution to the ROT problem
\begin{equation}
\text{ROT}(\mu_0,\mu_1)
=
\inf_{\rho,v}
\int_0^1\int_{\mathcal{X}}
\frac{1}{2}\|v_t(x)\|^2\rho_t(x)\,\dd x\,\dd t,
\end{equation}
subject to
\begin{equation}
\partial_t\rho_t+\nabla\cdot(\rho_t v_t)=\frac{\nu^2}{2}\Delta\rho_t,
\qquad
\rho_0=\mu_0,\quad \rho_1=\mu_1.
\end{equation}
The optimal dynamics coincide with the Schr\"odinger bridge $P^\star$. Based on this formulation, it is also clear that OT can be viewed as a limit case of SB where the reference stochastic process is chosen to be 'no moving' (\(\nu=0\)).

\subsection{Unbalanced OT}
In single-cell sequencing data, the number of observed cells may vary across time points because of cell proliferation and apoptosis. These birth-death processes can also affect the population-level distribution of gene expression. Previous studies have shown that ignoring such growth effects and considering only cell movement in gene expression space may lead to incorrect inferred dynamical trajectories \cite{Sha2024TIGON}. To account for growth, conventional OT must therefore be extended to the unbalanced setting. Specifically, sequencing snapshots at different time points are no longer regarded as samples from a probability distribution that evolves continuously over time, but rather from a continuously evolving measure whose changing total mass captures the birth-death dynamics of the cell population.

There are generally two approaches to model such unbalanced dynamics. The first introduces marginal penalties into static OT, allowing the static coupling to capture mass imbalance between the two distributions \cite{Eyring2024UOTFM,Klein2024GENOT}. The second augments dynamic OT with a penalty on mass variation, or equivalently on the growth rate, thereby explicitly modeling the underlying birth–death dynamics \cite{Sha2024TIGON,Wang2025VGFM,Peng2026WFRFM}.

\subsubsection{Static regularization}
A direct unbalanced extension of static OT is defined as
\begin{equation}
\label{UOT}
\begin{aligned}
\text{UOT}(\mu_0,\mu_1) &= \inf_{\gamma} \{\int_{\mathcal{X}^2}  \, C(x,y)\gamma(x,y)\mathrm{d} x\mathrm{d} y\\&+\lambda_1\operatorname{KL}(\int_\mathcal{X}\gamma(x,y)\mathrm{d} y\Vert \mu_0(x))+\lambda_2\operatorname{KL}(\int_\mathcal{X}\gamma(x,y)\mathrm{d} x\Vert \mu_1(y))\}
\end{aligned}
\end{equation}
where \(\gamma\) is now a coupling whose marginal need not coincide with \(\mu_0,\mu_1\). The OT term quantifies the cost of transporting mass, while the KL penalties on the marginals allow some mass to remain unmatched because of the imbalance. The resulting coupling can therefore define a transport plan between two measures with different total masses. However, this treatment of mass imbalance is purely static and does not model the dynamics underlying changes in mass over time.

\subsubsection{Dynamic UOT}
Another way to take unbalanced mass into account is to add a source term to the continuity equation for explicitly modelling the mass variation, as in \eqref{eq:uot-pde}:
\begin{equation}
\partial_t\rho_t+\nabla\cdot(\rho_t v_t)
=
g_t\rho_t.
\label{eq:uot-pde}
\end{equation}
Meanwhile, the dynamic OT cost is also augmented with an additional penalty on the growth rate \(g\).

\begin{equation}
\UOT(\mu_0,\mu_1)=\inf_{\rho,v,g}
\int_0^1\int_{\mathcal{X}}
\frac{1}{2}\left[
\|v_t(x)\|^2+\Psi(g_t(x))
\right]\rho_t(x)\,\dd x\,\dd t.
\label{eq:uot-action}
\end{equation}
subject to
\begin{equation}
\partial_t\rho_t+\nabla\cdot(\rho_t v_t)=g_t\rho_t,
\qquad
\rho_0=\mu_0,\quad \rho_1=\mu_1.
\label{eq:continuity with source}
\end{equation}

\subsubsection{Wasserstein-Fisher-Rao}
The best-understood quadratic instance of \eqref{eq:uot-action}--\eqref{eq:continuity with source}, where \(\Psi(g)=\delta^2g^2\), is known as the Wasserstein-Fisher-Rao (WFR) metric
\cite{Liero2016HK,Chizat2018WFR,Chizat2018UOT,Liero2018}.

\begin{equation}
\WFR^2_{\delta}(\mu_0,\mu_1)=\inf_{\rho,v,g}
\int_0^1\int_{\mathcal{X}}
\frac{1}{2}\Big(
\|v_t(x)\|^2+\delta^2g_t^2(x)
\Big)\rho_t(x)\,\dd x\,\dd t.
\label{eq:WFR-action}
\end{equation}
subject to
\begin{equation}
\partial_t\rho_t+\nabla\cdot(\rho_t v_t)=g_t\rho_t,
\qquad
\rho_0=\mu_0,\quad \rho_1=\mu_1.
\end{equation}
It actually defines a metric \(\WFR_{\delta}\) on \(\mathcal{M}_+(\mathcal{X})\), the space of all non-negative measures over \(\mathcal{X}\). Fortunately, the dynamic problem \eqref{eq:WFR-action} admits the following equivalent static formulation:
\begin{equation}
\label{static WFR}
\text{WFR}_{\delta}^2(\mu_0,\mu_1) = \inf_{(\gamma_0,\gamma_1)\in (\mathcal{M}_+(\mathcal{X}^2))^2} \int_{\mathcal{X}^2}  \, \text{WFR-DD}_{\delta}^2(\gamma_0(x,y)\delta_{x},\gamma_1(x,y)\delta_{y})\mathrm{d} x\mathrm{d} y,
\end{equation}
where \(\text{WFR-DD}_{\delta}^2(\gamma_0(x,y)\delta_{x},\gamma_1(x,y)\delta_{y})\) is the WFR cost between two Dirac measures
\begin{equation}
\text{WFR-DD}_{\delta}^2(m_0\delta_{x_0},m_1\delta_{x_1}) =\inf_{x,m}
\int_0^1
\frac{1}{2}\Big(
\|\dot{x}(t)\|^2+\delta^2(\frac{\dot{m}(t)}{m(t)})^2
\Big)m(t)\dd t,
\end{equation}
subject to
\begin{equation}
x(0)=x_0,\quad x(1)=x_1,\quad m(0)=m_0,\quad m(1)=m_1,
\end{equation}
which has a closed form
\begin{equation}
\label{dirac WFR}
\text{WFR-DD}_{\delta}^2(m_0\delta_{x_0},m_1\delta_{x_1}) = 2\delta^2(m_0+m_1-2\sqrt{m_0m_1}\overline{\cos}(\frac{\Vert x_0-x_1\Vert}{2\delta})). 
\end{equation}
where \(\overline{\cos}(x)=\cos(\min\{x,\frac{\pi}{2}\})\). When $\Vert x_0-x_1\Vert_2<\pi\delta$, the corresponding geodesic curve i.e. optimal transport path, named traveling Dirac is described by
\begin{equation}
\label{travelling dirac}
m(t)=At^2-2Bt+m_0, \quad m(t)\dot{x}(t)=\omega_0
\end{equation}
where $A,B,\omega_0$ can be computed as follows
\begin{equation}
\label{ABw}
\left\{
\begin{aligned}
&A=m_0+m_1-2\sqrt{\frac{m_0m_1}{1+\tau^2}}\ \ , \ \ B=m_0-\sqrt{\frac{m_0m_1}{1+\tau^2}}\\
&\omega_0=2\delta\tau \sqrt{\frac{m_0m_1}{1+\tau^2}}l\ \ ,  \ \tau=\operatorname{tan}(\frac{ \Vert x_1-x_0\Vert_2}{2\delta})
\end{aligned}
\right.
\end{equation}
where $l$ is the unit vector pointing from $x_0$ to $x_1$. 

\(\gamma_0,\gamma_1\) are called the semi-coupling, an unbalanced version of OT coupling. They satisfy the marginal conditions
\begin{equation}
\int_{\mathcal{X}}\gamma_0(x,y)\dd y=\mu_0(x),\quad \int_{\mathcal{X}}\gamma_1(x,y)\dd x=\mu_1(y), 
\end{equation}
Intuitively, the semi-coupling means that mass \(\gamma_0(x,y)\) was sent from \(x\), and \(\gamma_1(x,y)\) was received at \(y\) after transport and growth. By calculating the dual problem and the dual of the dual problem, \cite{Chizat2018UOT} proved that the static WFR problem is equivalent to an entropy-transport problem

\begin{equation}
\label{OET}
\begin{aligned}
\text{WFR}_{\delta}^2(\mu_0,\mu_1) &= 2\delta^2\inf_{\gamma\in\mathcal{M}_+(\mathcal{X}^2)} \{\int_{\mathcal{X}^2}  \, -2\operatorname{ln}\operatorname{\overline{\cos}}(\frac{\Vert x-y\Vert}{2\delta})\gamma(x,y)\mathrm{d} x\mathrm{d} y\\&+\operatorname{KL}(\int_\mathcal{X}\gamma(x,y)\mathrm{d} y\Vert \mu_0(x))+\operatorname{KL}(\int_\mathcal{X}\gamma(x,y)\mathrm{d} x\Vert \mu_1(y))\}
\end{aligned}
\end{equation}

The entropy-transport formulation \eqref{OET} is similar to the static regularized UOT problem \eqref{UOT}, but with a different transport cost. This entropy-transport endpoint problem can be efficiently solved by generalized
Sinkhorn scaling \cite{Chizat2017Scaling}. Following \cite{Liero2018,Peng2026WFRFM}, the desired semi-coupling can be recovered from the optimal coupling of (\ref{OET}) by

\begin{equation}
\gamma_0(x,y)=\frac{\gamma(x,y)}{\int_\mathcal{X}\gamma(x,z)\mathrm{d} z}\mu_0(x), \qquad\gamma_1(x,y)=\frac{\gamma(x,y)}{\int_\mathcal{X}\gamma(z,y)\mathrm{d} z}\mu_1(y).    
\end{equation}

\

\cite{Eyring2024UOTFM} utilized the static regularized UOT coupling to model unbalanced marginals. \cite{Sha2024TIGON} built a NeuralODE framework to solve the dynamic UOT, simultaneously modelling the transport velocity and the growth rate. Leveraging the static form and the entropy-transport form, \cite{Peng2026WFRFM} developed a flow matching framework for solving the dynamic WFR problem. \cite{Ying2026SUDO} further generalized this flow matching framework to general growth penalty \(\Psi\).

\subsection{Regularized unbalanced OT}
As discussed above, OT can be generalized to stochastic case by adding a diffusion term to the continuity equation, which is ROT; or to unbalanced case by adding a source term to the continuity equation and adding a growth penalty \(\Psi(g)\) to the cost, which is UOT. By combining the two components, one obtains the regularized unbalanced OT (RUOT) problem \eqref{eq:ruot-action}--\eqref{eq:FPK with source} \cite{BaradatLavenant2021,Zhang2025DeepRUOT} to simultaneously model both stochastic trajectory and varying mass
\begin{equation}
\RUOT(\mu_0,\mu_1)=\inf_{\rho,v,g}
\int_0^1\int_{\mathcal{X}}
\frac{1}{2}\left[
\|v_t(x)\|^2+\Psi(g_t(x))
\right]\rho_t(x)\,\dd x\,\dd t,
\label{eq:ruot-action}
\end{equation}
subject to
\begin{equation}
\partial_t\rho_t+\nabla\cdot(\rho_t v_t)=\frac{\nu^2}{2}\Delta\rho_t+g_t\rho_t,
\qquad
\rho_0=\mu_0,\quad \rho_1=\mu_1.
\label{eq:FPK with source}
\end{equation}

\subsection{Branching Schr\"odinger bridge}
Another way to model both stochastic noise and unbalanced mass is to find some unbalanced version of Schr\"odinger bridge. A direct extension is to introduce a coffin state into the state space, with transitions into and out of this state representing the destruction and creation of mass, respectively \cite{Chen2022VanishingSB,Pariset2023UDSB}. In biological processes, however, descendant cells arise through the division of ancestral cells rather than emerging from a hypothetical coffin state. A more biologically interpretable approach is therefore to model mass creation and destruction directly within the original state space. This requires the stochastic process itself to incorporate changes in mass, and one possible solution is to use a branching process. For example, replacing the reference stochastic process in the Schrödinger bridge problem with branching Brownian motion leads to the branching Schrödinger bridge problem \cite{BaradatLavenant2021}.

Branching Brownian motion (BBM) is a branching process where particles undergo both diffusion and branching. Mathematically, it is characterized by a doublet $(\nu,q)$, where $\nu\in\mathbb{R}$ dictates the scale of diffusion and $q\in\mathcal{M}_{+}(\mathbb{N})$ represents the branching mechanism—a finite, unnormalized measure over the natural numbers. From this mechanism, we can derive both the overall branching rate $\lambda=\sum_{k\in\mathbb{N}}q_k$ and the normalized offspring distribution $p=q/\lambda$.

Dynamically, a particle in a BBM system diffuses via standard Brownian motion scaled by $\nu$ (\(\nu\mathbb{W}\),\(\mathbb{W}\) is the standard Brownian motion). This continuous movement is interrupted at a random time $\tau\sim Exp(\lambda)$ governed by an internal exponential clock. At \(\tau\), the original particle undergoes a branching event to produce $k\sim p$ offspring, where $k=0$ simply indicates particle death, $k=1$ means nothing happens, $k=2$ indicates that the particle divides into two independent new particles, and so on. Each newly generated particle then independently restarts this exact same stochastic process. 

By constraining possible outcomes to strict duplication or death \(p_k=0,\ k\neq0,2\), BBM perfectly mirrors the underlying microscopic biological mechanisms of cell division and apoptosis. Furthermore, its inherent capacity to model discrete growth in population mass makes it a suitable framework for single-cell birth-death dynamics.

A surprising relation between the branching Schrödinger bridge problem and RUOT is that although the branching Schrödinger bridge problem  may be ill-posed, it can be relaxed to a corresponding RUOT problem which is convex and well-posed. Unlike RUOT, the stochastic process underlying the branching Schrödinger bridge is itself a branching process. It can therefore model discrete jumps in cell number, rather than only continuous changes governed by an ODE. This makes it possible to characterize cellular birth–death dynamics at a more microscopic level. From this perspective, \cite{Ying2026USB} tried to approximate the branching Schrödinger bridge problem via a flow matching framework.

\subsection{Multi-marginal extensions}
The discussion above has focused on optimal transport between two measures, corresponding to only two time points, 0 and 1. In general multi-time-point transcriptomic snapshot data, however, observations are available at more than two time points. A straightforward way to extend the above frameworks to the multi-time-point setting is to concatenate the pairwise path. 
\begin{equation}
\OT(\mu_{t_0},\mu_{t_1},\cdots,\mu_{t_k})
=
(t_k-t_0)\inf_{\rho,v}
\int_{t_0}^{t_k}\int_{\mathcal{X}}
\frac{1}{2}\|v_t(x)\|^2\rho_t(x)\,\dd x\,\dd t,
\end{equation}
subject to
\begin{equation}
\partial_t\rho_t+\nabla\cdot(\rho_t v_t)=0,
\qquad
\rho_{t_i}=\mu_{t_i},\quad i=0,1,\cdots,k.
\end{equation}
However, under this direct concatenation strategy, the optimal velocity field generally loses smoothness at each observation time, much like a piecewise-linear interpolant. Since the underlying biological dynamics are often expected to evolve smoothly, several multi-marginal approaches have also been proposed to explicitly model such temporal smoothness \cite{Shen2025MMRefine,Rohbeck2025MMFM,Lee2025MMSFM,
Theodoropoulos2025MomentumSB,Rathod2026SplineFlow}.

\subsection{Quadratic-form optimal transport}
Beyond OT, which is a linear programming of the transport plan \(\gamma\), a static quadratic-form optimal transport (QOT) problem is also defined and studied mathematically \cite{QOT}. Given two spaces \(\mathcal{X},\mathcal{Y}\), and a cost function \(C:(\mathcal{X}\times\mathcal{Y})^2\to\mathbb{R}\), the static QOT is defined as
\begin{equation}
\label{eq:general static QOT}
\begin{aligned}
&\text{QOT}(\mu_0,\mu_1) =\inf_{\gamma\in\Pi(\mu_0,\mu_1)} \int_{(\mathcal{X}\times\mathcal{Y})^2}  \, C(x,y,x',y')\gamma(x,y)\gamma(x',y')\mathrm{d} x\mathrm{d} y\mathrm{d} x'\mathrm{d} y'\\
\end{aligned}
\end{equation}
It is called the quadratic-form OT, since it is a quadratic programming of the transport plan. If we choose \(C(x,y,x',y')=|d_{\mathcal{X}}(x,x')-d_{\mathcal{Y}}(y,y')|^2\) where \((\mathcal{X},d_{\mathcal{X}}),(\mathcal{Y},d_{\mathcal{Y}})\) are two metric spaces, (\ref{eq:general static QOT}) recovers the Gromov-Wasserstein OT (GW-OT). This type of QOT has been widely used in single-cell trajectory inference \cite{gwot}. Intuitively, GW-OT preserves the local structure after transport. If we choose  \(C(x,y,x',y')=f(x,y)+g(x',y')\), (\ref{eq:general static QOT}) just reduces to the standard static OT with cost \(f+g\). By combining the standard OT cost and the GW-OT cost as a weighted sum, one gets the fused GW-OT (FGW-OT) \cite{FGWOT,Klein2025MOSCOT}, which considers both the transport cost and preservation of the local structure.

\subsection{The motivation of simulation-free}
To solve these problems, several algorithms have been proposed. For solving SB and extensions, iteration-based algorithms
such as DSB, DSBM, SB Flow, LightSB, BM$^2$, and UDSB iteratively update or refit a bridge
\cite{DeBortoli2021,Shi2023DSBM,DeBortoli2024SBFlow,
Gushchin2024LightSB,Peluchetti2025BM2,Pariset2023UDSB} to converge to the optimal SB type bridge. Simulation-based methods such as TrajectoryNet, MIOFlow, TIGON, DeepRUOT, VarRUOT, Neural LSB, FBSDE solvers, PISDE, and scNODE repeatedly integrate a learned ODE/SDE and optimize a trajectory level action via NeuralODE or variants \cite{Tong2020TrajectoryNet,Huguet2022MIOFlow,Sha2024TIGON,
Zhang2025DeepRUOT,Sun2025VarRUOT,KoshizukaSato2023,Chen2022FBSDE,
Jiang2024PISDE,Zhang2024FBSDE,Zhang2024scNODE,
Yeo2021PRESCIENT} for solving OT type flows. These methods are generally flexible, but their iterative optimization procedures or the need to backpropagate through entire trajectories can be computationally expensive, potentially leading to scalability issues on large datasets.

Several variational approaches avoid backpropagation through neural
ODE or SDE solvers, but remain computationally demanding. Mean-field
Langevin requires iterative particle updates and repeated transport
computations, Action Matching assumes access to intermediate marginals,
and Wasserstein Lagrangian Flows jointly optimize the marginal path and
action through a nested minimax problem
\cite{Chizat2022PathLangevin,Neklyudov2023Action,Neklyudov2024WLF}.

These limitations motivate the use of flow matching, which replaces
global path optimization with direct regression on tractable
endpoint-conditioned paths. Instead of repeatedly refitting a global bridge, integrating the current neural dynamics, or optimizing an unknown marginal path, conditional matching constructs tractable conditional paths from sampled endpoint pairs and regresses their conditional velocity, score, or growth rate targets. Through an appropriate marginalization trick, the learned field recovers the dynamics induced by the mixture of these conditional paths. Training can therefore be reduced to a simple regression task which is quite elementary in machine learning literature 
\cite{Lipman2023FM}.

\begin{figure}[ht]
    \centering
    \includegraphics[width=\linewidth]{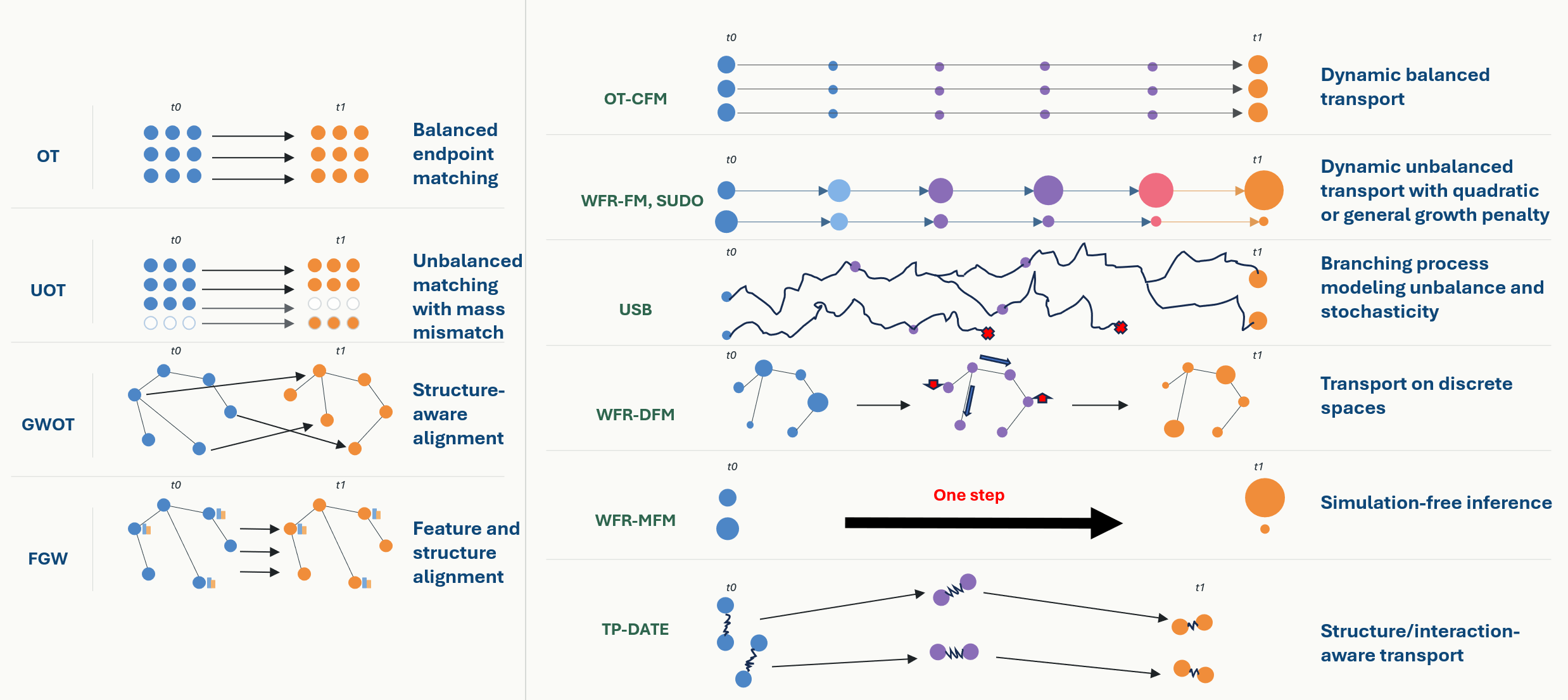}
    \caption{Representative examples of simulation-free optimal transport based dynamics.}
    \label{fig:work}
\end{figure}

Building on flow matching, previous work has developed simulation-free algorithms for most of the OT formulations discussed above. Representative examples (Figure \ref{fig:work}) include OT-CFM\cite{Tong2024OTCFM}, which solves dynamic OT using static couplings and displacement interpolation, and SF2M\cite{Tong2024SF2M}, which solves dynamic Schrödinger bridge problems using entropic OT couplings and Brownian bridges. WFR-FM\cite{Peng2026WFRFM} and SUDO\cite{Ying2026SUDO} extend these approaches to the unbalanced setting by approximating travelling Dirac paths and static couplings for UOT. By introducing branching stochastic processes, USB\cite{Ying2026USB} further accounts for both mass imbalance and stochasticity, providing a heuristic approximation to the unbalanced Schrödinger bridge. WFR-DFM \cite{Ying2026WFRDFM} extends the state-space setting from Euclidean spaces to discrete spaces, broadening the applicability of OT theory. WFR-MFM\cite{Wang2026WFRMFM} combines unbalanced flow matching with the one-step generation principle of mean flow, making inference simulation-free as well and further reducing computational cost. TP-DATE\cite{Ying2026DynamicGW} introduces a new flow matching paradigm that allows conditional paths to interact, thereby establishing a theoretical framework for dynamic QOT from a flow matching perspective, together with an efficient solution methodology. In the following discussion, we focus primarily on using flow matching to solve balanced and unbalanced OT problems in a simulation-free manner.

\section{Learning marginals from conditionals via flow matching}
\label{sec:theory}

Let \(\mu_0,\mu_1\) be probability densities, the goal of flow matching is to find a velocity field \(v\) which transports \(\mu_0\) to \(\mu_1\), or equivalently, solves the boundary value problem 
\begin{equation}
\partial_t\rho_t+\nabla\cdot(\rho_tv_t)=0,\qquad \rho_0=\mu_0,\quad \rho_1=\mu_1.
\end{equation}

The idea behind flow matching is straightforward: directly regress a velocity field that satisfies the conditions described above. Therefore, the flow matching loss is 
\begin{equation}
\label{eq:FM loss}
\mathcal{L}_{\text{FM}}(\theta)
=
\int_0^1\int_{\mathcal{X}}
\|v_\theta(x,t)-v_t(x)\|^2
\rho_t(x)\,\dd x\,\dd t   
\end{equation}
where \(v_{\theta}(x,t)\) is a neural network parameterized by \(\theta\).

Unfortunately, the target velocity field \(v\) is intractable and therefore cannot be regressed directly. The guiding principle is that population-level dynamics can be viewed as an aggregation or average of individual-level dynamics. This idea leads to conditional flow matching \cite{Lipman2023FM}.

\subsection{Conditional path and marginalization}
Let $z$ denote an endpoint pair \((x_0,x_1)\) or another latent condition with probability density \(q(z)\). The conditional probability path \(\rho_t(x|z)\) and the conditional velocity field \(v_t(x|z)\) satisfy the conditional continuity equation
\begin{equation}
\partial_t\rho_t(x\mid z)
+
\nabla\cdot\!\left(
\rho_t(x\mid z)v_t(x\mid z)
\right)
=0.
\label{eq:conditional continuity}
\end{equation}
The corresponding marginal path is defined as averaging all conditional paths w.r.t \(q(z)\)
\begin{equation}
\rho_t(x)=\int \rho_t(x\mid z)q(z)\dd z.
\label{eq:marginal-mixture}
\end{equation}
The first main theorem for flow matching is the marginalization trick.
\begin{theorem}[Marginalization]
\label{thm:conditional-marginal}
Suppose that differentiation and integration in \eqref{eq:marginal-mixture}
may be interchanged and $\rho_t(x)>0$. Then the marginal velocity field
\begin{equation}
v_t(x)
=
\frac{\int \rho_t(x\mid z)v_t(x\mid z)q(z)\dd z}
     {\rho_t(x)}
\label{eq:marginal-velocity}
\end{equation}
generates the marginal path through
\begin{equation}
\partial_t\rho_t(x)+\nabla\cdot(\rho_t(x)v_t(x))=0.
\end{equation}
\end{theorem}
This theorem states that if each conditional velocity field generates \eqref{eq:conditional continuity}, then the posterior-weighted marginal field \eqref{eq:marginal-velocity} generates the mixture path \eqref{eq:marginal-mixture}.

Unlike the marginal velocity field, the conditional probability paths and conditional velocity fields can be explicitly designed and are therefore tractable. For example, when \(z\) represents an endpoint pair \((x_0,x_1)\), we may choose the conditional probability path to be a Dirac measure moving along the constant speed straight line connecting the two endpoints.
\begin{equation}
\rho_t(x|x_0,x_1)=\delta_{(1-t)x_0+tx_1}(x)
\end{equation}
The corresponding conditional velocity is simply the difference between their coordinates. 
\begin{equation}
v_t(x|x_0,x_1)=x_1-x_0
\end{equation}
Thus, although the marginal flow matching loss (\ref{eq:FM loss}) is intractable, regressing the conditional velocity field is feasible. This inspires the conditional flow matching loss
\begin{equation}
\mathcal{L}_{\text{CFM}}(\theta)
=
\int_0^1\int\int_{\mathcal{X}}
\|v_\theta(x,t)-v_t(x|z)\|^2
\rho_t(x|z)q(z)\dd x\dd z\dd t,   
\end{equation}
or equivalently,
\begin{equation}
\label{eq:CFM loss}
\mathcal{L}_{\text{CFM}}(\theta)
=\mathbb{E}_{t\sim\mathcal{U}[0,1],z\sim q(z),x\sim\rho_t(x|z)}
\|v_\theta(x,t)-v_t(x|z)\|^2.
\end{equation}
The second main theorem for flow matching shows the equivalence between the two losses.
\begin{theorem}[Conditional regression equivalence]
\label{the:conditional-regression}
Under square integrability, the conditional and marginal objectives have the same parameter-dependent terms and therefore the same gradients.
\begin{equation}
\nabla_{\theta}\mathcal{L}_{\text{CFM}}(\theta)=\nabla_{\theta}\mathcal{L}_{\text{FM}}(\theta)
\end{equation}
\end{theorem}
This theorem establishes that minimizing the conditional loss (\ref{eq:CFM loss}) is equivalent to minimizing the marginal loss (\ref{eq:FM loss}). Consequently, we can learn the desired intractable marginal velocity field by regressing the tractable conditional velocity field.

A direct example is obtained by taking \(z\) to be an endpoint pair \((x_0,x_1)\), choosing the conditional path as the constant-speed Dirac path along the straight line connecting the two endpoints, and letting \(q(z)\) be a coupling \(\gamma(x_0,x_1)\) between \(\mu_0\) and \(\mu_1\), such as the independent coupling \(\mu_0\otimes\mu_1\) or any admissible couplings. The two theorems above then guarantee that the optimal solution to the conditional flow matching loss yields a marginal velocity field that transports \(\mu_0\) to \(\mu_1\). The boundary value is satisfied since
\begin{equation}
\left\{
\begin{aligned}
\rho_0(x)=\int\delta_{x_0}(x)\gamma(x_0,x_1)\dd x_0 \dd x_1=\int\gamma(x,x_1)\dd x_1=\mu_0(x)\\
\rho_1(x)=\int\delta_{x_1}(x)\gamma(x_0,x_1)\dd x_0 \dd x_1=\int\gamma(x_0,x)\dd x_0=\mu_1(x)
\end{aligned}
\right .
\end{equation}
Therefore, the core of flow matching lies in the design of the coupling and the conditional paths. Although any valid choice yields a marginal velocity field that transports \(\mu_0\) to \(\mu_1\), different designs can induce different dynamics at intermediate times.

\subsection{Score matching}
The flow matching framework assumes conditional paths to be governed by an ODE which is deterministic. To model an SDE based dynamics, one has to refer to the stochastic extension of flow matching, which is known as score matching \cite{Tong2024SF2M}.

Replacing the ODE dynamics by SDE dynamics, the continuity equation
\begin{equation}
\partial_t\rho_t+\nabla\cdot(\rho_tv_t)=0
\end{equation}
is replaced by a Fokker-Planck equation
\begin{equation}
\label{eq:FPK2}
\partial_t\rho_t+\nabla\cdot(\rho_tv_t)=\frac{\nu^2}{2}\Delta\rho_t.
\end{equation}
To utilize flow matching, one can change the variable to obtain an equivalent continuity equation 
\begin{equation}
\label{eq:probability flow}
\partial_t\rho_t+\nabla\cdot(\rho_tv_t^\circ)=0,\qquad v_t^\circ=v_t-\frac{\nu^2}{2}\nabla\ln\rho_t.
\end{equation}
The corresponding ODE dynamics is known as the probability flow ODE, which means that (\ref{eq:FPK2}) and (\ref{eq:probability flow}) generate the same probability flow \(\rho_t\) by different dynamics. \(v_t^\circ\) can be learned by flow matching. But, to recover the true SDE dynamics, one actually needs to learn \(v_t\). To obtain \(v_t\) given \(v_t^\circ\), one also needs to learn \(s_t(x)=\nabla_x\ln\rho_t(x)\), known as the score function. Similarly to flow matching, it is also possible to regress the marginal score function by regressing a tractable conditional score. 

\subsection{Unbalanced flow matching}
Another extension of flow matching is generalizing probability densities to measures \cite{Peng2026WFRFM}. Now consider an unbalanced dynamics
\begin{equation}
\left \{
\begin{aligned}
&\dd x_t=v_t(x_t)\dd t\\
&\dd \ln m_t=g_t(x_t)\dd t
\end{aligned}
\right .
\end{equation}
where each particle \(x_t\) is assigned a time-dependent mass \(m_t\). The term \(g_t\) is called growth rate. The corresponding population-level dynamics is governed by a continuity equation with source term
\begin{equation}
\partial_t\rho_t+\nabla\cdot(\rho_tv_t)=g_t\rho_t.
\end{equation}
To reduce the unbalanced dynamics to balanced cases, for a conditional measure path \(\rho_t(x|z)\), one can decouple the mass term and the density term. 
\begin{equation}
\rho_t(x|z)=m_t(z)\tilde{\rho}_t(x|z)
\end{equation}
where \(\tilde{\rho}_t(x|z)\) is a probability density. By direct calculations, the conditional path
\begin{equation}
\partial_t\rho_t(x\mid z)
+
\nabla\cdot\!\left(
\rho_t(x\mid z)v_t(x\mid z)
\right)
=g_t(x|z)\rho_t(x|z)
\end{equation}
is equivalent to
\begin{equation}
\partial_t\tilde{\rho}_t(x\mid z)
+
\nabla\cdot\!\left(
\tilde{\rho}_t(x\mid z)v_t(x\mid z)
\right)
=\left(g_t(x|z)-\partial_t\ln m_t(z)\right)\tilde{\rho}_t(x|z).  
\end{equation}
A simple solution to this equation can be obtained by solving
\begin{equation}
\left\{
\begin{aligned}
&\partial_t\tilde{\rho}_t(x\mid z)
+
\nabla\cdot\!\left(
\tilde{\rho}_t(x\mid z)v_t(x\mid z)
\right)
=0\\
&g_t(x|z)=\partial_t\ln m_t(z)
\end{aligned}
\right .
\end{equation}
This decoupled formulation is sufficiently simple: the velocity field is responsible only for changes in the shape of the measure, whereas the growth rate governs only changes in its total mass. The marginal velocity field and marginal growth rate can both be learned through flow matching style regression.

\subsection{A unified framework}
Building on the above developments, \cite{Ying2026USB} proposed a unified flow matching based framework for learning stochastic dynamics with unbalanced mass, termed unbalanced score matching. The following section is adapted from their original paper for showing the theory and techniques of the unbalanced score matching framework. Consider a conditional measure path satisfying the unbalanced Fokker-Planck equation
\begin{equation}
\partial_t\rho_t(x\mid z)
+
\nabla\cdot\!\left(
\rho_t(x\mid z)v_t(x\mid z)
\right)
=\frac{\nu^2}{2}\Delta\rho_t(x|z)+ g_t(x|z)\rho_t(x|z), 
\end{equation}
with the marginal measure path defined as \(\rho_t(x)=\int\rho_t(x|z)q(z)\dd z\), the marginalization theorem holds.
\begin{theorem}[Marginalization]
\label{thm:marginalization}
Suppose that differentiation and integration in \eqref{eq:marginal-mixture} may be interchanged and $\rho_t(x)>0$. Then the marginal velocity field and growth rate
\begin{equation}
v_t(x)
=
\frac{\int \rho_t(x\mid z)v_t(x\mid z)q(z)\dd z}
     {\rho_t(x)},\quad 
g_t(x)
=
\frac{\int \rho_t(x\mid z)g_t(x\mid z)q(z)\dd z}
     {\rho_t(x)}
\label{eq:marginals}
\end{equation}
generate the marginal path through
\begin{equation}
\partial_t\rho_t(x)+\nabla\cdot(\rho_t(x)v_t(x))=\frac{\nu^2}{2}\Delta\rho_t(x)+g_t(x)\rho_t(x).
\end{equation}
The score function also satisfies the marginalization identity
\begin{equation}
s_t(x)=\frac{\int \rho_t(x\mid z)s_t(x\mid z)q(z)\dd z}
     {\rho_t(x)}.
\end{equation}
\end{theorem}
\begin{proof}
The proof is by direct calculation.
\begin{equation*}
\begin{aligned}
\partial_t\rho_t(x)&=\frac{d}{dt}\int \rho_t(x| z)q(z)\mathrm{d} z=\int \partial_t \rho_t(x| z)q(z)\mathrm{d} z\\
&=\int -\nabla_{x}\cdot(v_t(x| z) \rho_t(x| z))q(z)\mathrm{d} z+\int \frac{\nu^2}{2}\Delta_{x}\rho_t(x|z)q(z)\mathrm{d} z + \int g_t(x| z) \rho_t(x| z)q(z)\mathrm{d} z\\
&=-\nabla_{x}\cdot\int v_t(x| z) \rho_t(x| z)q(z)\mathrm{d} z+\frac{\nu^2}{2}\Delta_{x}\int\rho_t(x|z)q(z)\mathrm{d} z+\int g_t(x| z) \rho_t(x| z)q(z)\mathrm{d} z\\
&=-\nabla_{x}\cdot\big{(}\rho_t(x)\int v_t(x| z) \frac{\rho_t(x| z)q(z)}{\rho_t(x)}\mathrm{d} z\big{)}+\frac{\nu^2}{2}\Delta_{x}\rho_t(x)+\rho_t(x)\int g_t(x| z) \frac{\rho_t(x| z)q(z)}{\rho_t(x)}\mathrm{d} z\\
&=-\nabla_{x}\cdot(\rho_t(x)v_t(x))+\frac{\nu^2}{2}\Delta_{x}\rho_t(x)+\rho_t(x)g_t(x)\\
s_t(x) &= \nabla_{x}\operatorname{ln}\rho_t(x)=\frac{1}{\rho_t(x)}\nabla_{x}\rho_t(x)=\frac{1}{\rho_t(x)}\nabla_{x}\int\rho_t(x| z)q(z)\,\mathrm{d}z\\&=\frac{1}{\rho_t(x)}\int\nabla_{x}\rho_t(x| z)q(z)\,\mathrm{d}z=\frac{1}{\rho_t(x)}\int \nabla_{x}\operatorname{ln}\rho_t(x| z)\rho_t(x| z)q(z)\,\mathrm{d}z\\&=\int s_t(x| z)\frac{\rho_t(x| z)q(z)}{\rho_t(x)}\,\mathrm{d}z\\
\end{aligned}
\end{equation*}
\end{proof}

A direct generalization to the flow matching loss here is the unbalanced score matching loss
\begin{equation}
\label{eq:USM loss}
\mathcal{L}_{\text{USM}}(\theta)=
\int_{0}^{1}\int_\mathcal{X} (\left\| v_{\theta}(x,t) - v^{\circ}_t(x) \right\|_2^2+\left| g_{\theta}(x,t) - g_t(x) \right|^2
+\lambda^2(t)\left\| s_{\theta}(x,t) - s_t(x) \right\|_2^2)\rho_t(x)\mathrm{d} x\mathrm{d}t
\end{equation}
where \(v_{\theta},g_{\theta},s_{\theta}\) are neural networks for regressing the velocity field, growth rate, and score function. Though these marginals are intractable, the regression can be done by regressing the conditionals, which leads to the conditional unbalanced score matching loss

\begin{equation}
\label{eq:CUSM loss}
\mathcal{L}_{\text{CUSM}}(\theta)=
\mathbb{E}m_t(z)[\left\| v_{\theta}(x,t) - v^{\circ}_t(x|z) \right\|_2^2
+\left| g_{\theta}(x,t)- g_t(x|z) \right|^2
+\lambda^2(t)\left\| s_{\theta}(x,t) - s_t(x|z) \right\|_2^2]
\end{equation}
where the expectation is taken over \(t\sim \mathcal{U}[0,1], z\sim q(z), x\sim \tilde{\rho}_t(x| z)\). The following theorem guarantees the equivalence between \eqref{eq:USM loss} and \eqref{eq:CUSM loss}.

\begin{theorem}
If $\rho_t(x) > 0$ for all $x \in \mathcal{X}$ and $t \in [0,1]$, and $q(z)$ is independent of $x$ and $t$, then $\mathcal{L}_{{\rm USM}} (\theta)=\mathcal{L}_{{\rm CUSM}}(\theta)+C$, where $C$ is independent of $\theta$. Thus they have identical gradients w.r.t $\theta$, i.e.
\[
\nabla_{\theta} \mathcal{L}_{{\rm USM}}(\theta) = \nabla_{\theta} \mathcal{L}_{{\rm CUSM}}(\theta).
\]
\end{theorem}
\begin{proof}
By direct calculation,
\[
\begin{aligned}
\mathcal{L}_{\text{USM}}(\theta)
&=
\mathbb{E}_{t\sim\mathcal{U}[0,1]}\int_{\mathcal{X}}\Big(\|v_{\theta}(x,t)\|_2^2
-2\langle v_{\theta}(x,t),v^{\circ}_t(x)\rangle
+\|g_{\theta}(x,t)\|_2^2
-2\langle g_{\theta}(x,t),g_t(x)\rangle\\
&\qquad\qquad\qquad\qquad+\lambda^2(t)\big(\|s_{\theta}(x,t)\|_2^2-2\langle s_{\theta}(x,t),s_t(x)\rangle\big)\Big)\rho_t(x)\mathrm{d}x+C.\\
&=
\mathbb{E}_{t\sim\mathcal{U}[0,1]}\int_{\mathcal{X}}\int\Big(\|v_{\theta}(x,t)\|_2^2
-2\langle v_{\theta}(x,t),v^{\circ}_t(x\vert z)\rangle
+\|g_{\theta}(x,t)\|_2^2
-2\langle g_{\theta}(x,t),g_t(x\vert z)\rangle\\
&\qquad\qquad\qquad\qquad+\lambda^2(t)\big(\|s_{\theta}(x,t)\|_2^2-2\langle s_{\theta}(x,t),s_t(x\vert z)\rangle\big)\Big)\,
m_t(z)\tilde{\rho}_t(x\vert z)q(z)\,\mathrm{d}z\,\mathrm{d}x+C\\
&=\mathbb{E}_{t\sim\mathcal{U}[0,1]}\int_{\mathcal{X}}\int \Big(\left\| v_{\theta}(x,t) - v^{\circ}_t(x\vert z) \right\|_2^2
+\left\| g_{\theta}(x,t)- g_t(x\vert z) \right\|_2^2\\
&\qquad\qquad\qquad\qquad+\lambda^2(t)\left\| s_{\theta}(x,t) - s_t(x\vert z) \right\|_2^2\Big)m_t(z)\tilde{\rho}_t(x\vert z)q(z)\mathrm{d}z\,\mathrm{d}x+C\\
&=\mathbb{E}_{t\sim \mathcal{U}[0,1], z\sim q(z), x\sim \tilde{\rho}_t(x\vert z)}m_t(z)\Big(\left\| v_{\theta}(x,t) - v^{\circ}_t(x\vert z) \right\|_2^2
+\left\| g_{\theta}(x,t)- g_t(x\vert z) \right\|_2^2\\
&\qquad\qquad\qquad\qquad+\lambda^2(t)\left\| s_{\theta}(x,t) - s_t(x\vert z) \right\|_2^2\Big)+C\\
&=\mathcal{L}_{\text{CUSM}}(\theta)+C
\end{aligned}
\]
where \(C\) is independent of \(\theta\). Since the constant $C$ is independent of $\theta$, we have
\[
\nabla_{\theta} \mathcal{L}_{\text{USM}}(\theta) = \nabla_{\theta} \mathcal{L}_{\text{CUSM}}(\theta)
\]
\end{proof}

By virtue of these two theorems, when our goal is to learn dynamics that transport \(\mu_0\) to \(\mu_1\), it suffices to specify a coupling \(q(z)\) and design a family of conditional paths \(\rho_t(x|z)\). We can then learn the corresponding marginal quantities by regressing their conditional counterparts, namely, by optimizing the conditional loss. A general procedure for deriving the conditional quantities from a Gaussian conditional path is given below.

\begin{proposition}
For \(\rho_t(x|z)=m_t(z)\mathcal{N}(x\vert \eta_t(z),\sigma^2_t(z)\mathrm{I})\) 
\begin{equation}
\label{eq:USM conditionals}
\left \{
\begin{aligned}
&v^{\circ}_t(x\vert z) = \frac{\sigma_t'(z)}{\sigma_t(z)} \big(x - \eta_t(z)\big) + \eta_t'(z)\\
&g_t(x\vert z) = \partial_t \ln m_t(z)\\
&s_t(x\vert z)= -\frac{x - \eta_t(z)}{\sigma_t^2(z)} 
\end{aligned}
\right .
\end{equation}
\end{proposition}
\begin{proof}
Using the mass–shape decoupling technique from unbalanced flow matching, we readily obtain the following equivalent formulation of the conditional unbalanced Fokker-Planck equation:
\begin{equation}
\partial_t\tilde{\rho}_t(x\vert z)+\nabla_{x}\cdot(v_t(x\vert z)\tilde{\rho}_t(x\vert z))=\frac{\nu^2}{2}\Delta_{x}\tilde{\rho}_t(x\vert z)+\tilde{\rho}_t(x\vert z)\big(g_t(x\vert z)-\partial_t\operatorname{ln}m_t(z)\big)
\end{equation}
By applying the probability flow ODE trick, it is further equivalent to
\begin{equation}
\partial_t\tilde{\rho}_t(x\vert z)+\nabla_{x}\cdot(v^\circ_t(x\vert z)\tilde{\rho}_t(x\vert z))=\tilde{\rho}_t(x\vert z)\big(g_t(x\vert z)-\partial_t\operatorname{ln}m_t(z)\big)
\end{equation}
where \(v_t^\circ(x|z)=v_t(x|z)-\frac{\nu^2}{2}\nabla_x\ln\rho_t(x|z)\). A simple solution to this equation can be obtained by
\begin{equation}
\left\{
\begin{aligned}
&\partial_t\tilde{\rho}_t(x\mid z)
+
\nabla\cdot\!\left(
\tilde{\rho}_t(x\mid z)v_t^\circ(x\mid z)
\right)
=0\\
&g_t(x|z)=\partial_t\ln m_t(z)
\end{aligned}
\right .
\end{equation}
It is easy to check (\ref{eq:USM conditionals}) solves the above equation by direct calculation.
\end{proof}

Following \cite{Tong2024SF2M,Ying2026USB}, for numerical stability, one often uses a weighting schedule \(\lambda(t)\) to normalize the unbounded score loss. For example, when using Gaussian measure paths with variance \(\nu^2t(1-t)\mathrm{I}\), the score is \(-\frac{x-\eta_t}{\nu^2t(1-t)}\) which leads to infinite score loss near \(t=0,1\). One can then use \(\lambda(t)=\nu\sqrt{t(1-t)}\). The regression target of the weighted score net \(\lambda(t)s_{\theta}(x,t)\) is simplified to a standard Gaussian noise \(\epsilon_t\sim\mathcal{N}(0,\mathrm{I})\).
\begin{equation}
\begin{aligned}
\lambda^2(t)\left\| s_{\theta}(x,t) - s_t(x\vert z) \right\|_2^2&=\left\| \lambda(t)s_{\theta}(x,t) - \frac{\eta_t-x}{\nu\sqrt{t(1-t)}} \right\|_2^2\\
&\overset{(1)}{=}\left\| \lambda(t)s_{\theta}(x,t) + \epsilon_t \right\|_2^2
\end{aligned}
\end{equation}
In \((1)\), note that \(x\sim\mathcal{N}(\eta_t,\nu^2t(1-t)\mathrm{I})\), hence \(\frac{x-\eta_t}{\nu\sqrt{t(1-t)}}=\epsilon_t\sim\mathcal{N}(0,\mathrm{I})\). This commonly used trick stablizes the training.

\subsection{Flexible design of couplings and conditional paths}

The preceding results reveal the flexibility of conditional flow matching. Let \(\gamma(x_0,x_1)\) be any coupling between \(\mu_0\) and \(\mu_1\), and let each endpoint pair define a valid conditional path
\(\rho_t(x\mid x_0,x_1)\) satisfying
\[
\rho_0(x\mid x_0,x_1)=\delta_{x_0}(x),
\qquad
\rho_1(x\mid x_0,x_1)=\delta_{x_1}(x).
\]
Then the corresponding marginal path
\[
\rho_t(x)
=
\int
\rho_t(x\mid x_0,x_1)
\gamma(x_0,x_1)\,\mathrm{d}x_0\mathrm{d}x_1
\]
automatically satisfies
\[
\rho_0=\mu_0,
\qquad
\rho_1=\mu_1.
\]
Moreover, the marginalization identities \eqref{eq:marginal-velocity} and \eqref{eq:marginals} guarantee that the marginal velocity, growth rate, and score obtained by posterior-weighted averaging generate the mixture path \eqref{eq:marginal-mixture}.

Therefore, the endpoint distributions can be matched for any valid choice of coupling and conditional paths. Nevertheless, the resulting intermediate dynamics are generally not unique. The coupling determines which endpoint states are connected and how strongly each conditional path is weighted, whereas the conditional path determines how each particle moves, diffuses, or changes mass between the observations. Equivalently, the population-level field is a posterior-weighted average of the conditional fields,
\[
v_t(x)
=\frac{\int \rho_t(x|x_0,x_1)v_t(x|x_0,x_1)\gamma(x_0,x_1)\dd x_0\dd x_1}
     {\rho_t(x)}=
\mathbb{E}\!\left[
v_t(x|x_0,x_1)\mid X_t=x
\right],
\]
with analogous identities for the growth rate and score.

Consequently, flow matching should be viewed as a flexible construction principle rather than a unique dynamical model. Different choices of coupling and conditional path always produce endpoint-consistent flows, but may induce substantially different dynamics. To obtain a simulation-free solver for a specific OT, SB, or UOT problem, these two components must be chosen consistently with the corresponding transport geometry. The following sections review existing methods precisely through their choices of coupling and conditional path.

\section{Balanced simulation-free solvers}
\subsection{Optimal transport: OT coupling and constant velocity interpolations}

The simplest geometry-consistent example is optimal transport conditional flow matching (OT-CFM) \cite{Tong2024OTCFM}. Let \(\pi^\star\) be an optimal coupling for the quadratic static OT problem
\begin{equation}
\operatorname*{inf}_{\pi}
\int_{\mathcal{X}^2}
\frac{1}{2}\|x_1-x_0\|^2
\,\pi(x_0,x_1)\dd x_0\dd x_1.
\label{eq:ot-cfm-coupling}
\end{equation}
For each endpoint pair \(z=(x_0,x_1)\sim\pi^\star\), OT-CFM chooses the constant-speed displacement path
\begin{equation}
X_t(x_0,x_1)
=
(1-t)x_0+tx_1,
\label{eq:ot-linear-path}
\end{equation}
or equivalently,
\begin{equation}
\rho_t(x\mid x_0,x_1)
=
\delta_{(1-t)x_0+tx_1}(x),
\qquad
v_t(x\mid x_0,x_1)
=
x_1-x_0.
\label{eq:ot-cfm-conditionals}
\end{equation}
The induced marginal path is therefore
\begin{equation}
\rho_t
=
\big((1-t)\operatorname{pr}_0+t\operatorname{pr}_1\big)_{\#}
\pi^\star,
\label{eq:displacement-interpolation}
\end{equation}
which is precisely the displacement interpolation associated with the optimal coupling.

By the marginalization theorem, the corresponding marginal velocity is the posterior average of the constant conditional velocities,
\begin{equation}
v_t(x)
=
\mathbb{E}_{\pi^\star}
\left[
X_1-X_0
\mid
(1-t)X_0+tX_1=x
\right],
\label{eq:ot-cfm-marginal-velocity}
\end{equation}
and it generates \(\rho_t\) through the continuity equation. Hence, the conditional regression objective
\begin{equation}
\mathcal{L}_{\mathrm{OT\text{-}CFM}}(\theta)
=
\mathbb{E}_{\substack{
t\sim\mathcal{U}[0,1],\\
(X_0,X_1)\sim\pi^\star}}
\left\|
v_\theta\big((1-t)X_0+tX_1,t\big)
-
(X_1-X_0)
\right\|^2
\label{eq:ot-cfm-loss}
\end{equation}
learns this marginal velocity field without integrating the current neural ODE during training.

The construction \eqref{eq:ot-cfm-coupling}--\eqref{eq:ot-cfm-conditionals} does more than merely connect the two endpoint distributions. Indeed, Jensen's inequality gives
\begin{equation}
\begin{aligned}
\int_0^1\int_{\mathcal{X}}
\frac{1}{2}\|v_t(x)\|^2\rho_t(x)\,\mathrm{d}x\,\mathrm{d}t
&\leq
\int_0^1
\frac{1}{2}\mathbb{E}_{\pi^\star}
\|X_1-X_0\|^2
\,\mathrm{d}t\\
&=
\int_{\mathcal{X}^2}
\frac{1}{2}\|x_1-x_0\|^2
\,\pi^\star(\mathrm{d}x_0,\mathrm{d}x_1)\\
&=
W_2^2(\mu_0,\mu_1).
\end{aligned}
\label{eq:ot-cfm-upper-bound}
\end{equation}
On the other hand, since \((\rho_t,v_t)\) is a feasible solution of the continuity equation connecting \(\mu_0\) and \(\mu_1\), the Benamou--Brenier formulation implies
\begin{equation}
W_2^2(\mu_0,\mu_1)
\leq
\int_0^1\int_{\mathcal{X}}
\frac{1}{2}\|v_t(x)\|^2\rho_t(x)\,\mathrm{d}x\,\mathrm{d}t.
\label{eq:ot-cfm-lower-bound}
\end{equation}
Combining \eqref{eq:ot-cfm-upper-bound} and
\eqref{eq:ot-cfm-lower-bound} yields equality. Therefore,
\((\rho_t,v_t)\) is an optimal solution of the dynamic OT problem
\cite{BenamouBrenier2000}.

This argument illustrates why both components are essential. The optimal coupling \(\pi^\star\) selects endpoint pairs minimizing the total quadratic displacement, while the straight conditional path is the constant-speed geodesic between each selected pair. Their superposition consequently produces the Wasserstein displacement geodesic at the population level. If either the coupling is replaced by a nonoptimal one or the linear conditional path is replaced by another interpolation, the resulting marginal flow may still transport \(\mu_0\) to \(\mu_1\), but it is no longer guaranteed to minimize the dynamic OT action.

\subsection{Schr\"odinger bridge: entropic OT coupling and Brownian bridges}

The stochastic counterpart of OT-CFM is score and flow matching for Schr\"odinger bridges (SF2M) \cite{Tong2024SF2M}. Its construction follows directly from the static--conditional decomposition of the Schr\"odinger bridge introduced in \eqref{eq:KL disintegration}--\eqref{eq:SB integral}.

Let the reference process be the Brownian motion \(\mathbb{Q}=\nu\mathbb{W}\), whose diffusion coefficient is \(\nu\). The optimal endpoint coupling is the solution of the entropy-regularized OT problem
\begin{equation}
\pi^\star_{\nu^2}
=
\operatorname*{arg\,min}_{\pi}
\left\{
\int_{\mathcal{X}^2}
\frac{1}{2}\|x_1-x_0\|^2\,
\pi(\mathrm{d}x_0,\mathrm{d}x_1)
+
\nu^2
\KL(\pi\Vert\mu_0\otimes\mu_1)
\right\}.
\label{eq:sf2m-coupling}
\end{equation}
For each endpoint pair \(z=(x_0,x_1)\sim\pi^\star_{\nu^2}\), SF2M chooses the corresponding Brownian bridge as the conditional path. At \(t\in(0,1)\), its conditional marginal is
\begin{equation}
\rho_t(x\mid x_0,x_1)
=
\mathcal{N}
\left(
x\;\middle|\;
\eta_t(x_0,x_1),
\nu^2t(1-t)\mathrm{I}
\right),
\qquad
\eta_t(x_0,x_1)
=
(1-t)x_0+tx_1.
\label{eq:sf2m-conditional-path}
\end{equation}

The conditional score is available in closed form:
\begin{equation}
s_t(x\mid x_0,x_1)
=
\nabla_x\log\rho_t(x\mid x_0,x_1)
=
-
\frac{x-\eta_t(x_0,x_1)}
{\nu^2t(1-t)}.
\label{eq:sf2m-conditional-score}
\end{equation}
Moreover, regarding the Gaussian bridge marginals as a deterministic probability flow, the corresponding conditional probability-flow velocity is
\begin{equation}
v_t^\circ(x\mid x_0,x_1)
=
x_1-x_0
+
\frac{1-2t}{2t(1-t)}
\left(
x-\eta_t(x_0,x_1)
\right).
\label{eq:sf2m-conditional-flow}
\end{equation}
Indeed, substituting \(\eta_t' = x_1-x_0\) and \(\sigma_t=\nu\sqrt{t(1-t)}\) into the Gaussian flow formula gives
\[
v_t^\circ(x\mid x_0,x_1)
=
\eta_t'
+
\frac{\sigma_t'}{\sigma_t}
(x-\eta_t).
\]

SF2M jointly regresses the conditional targets in \eqref{eq:sf2m-conditional-score} and \eqref{eq:sf2m-conditional-flow}:
\begin{equation}
\begin{aligned}
\mathcal{L}_{\mathrm{SF2M}}(\theta)
=
\mathbb{E}_{\substack{
t\sim\mathcal{U}[0,1],\\
(X_0,X_1)\sim\pi^\star_{\nu^2},\\
X_t\sim\rho_t(\cdot\mid X_0,X_1)}}
\Big[
&
\left\|
v_\theta^\circ(X_t,t)
-
v_t^\circ(X_t\mid X_0,X_1)
\right\|^2
\\
&+
\lambda^2(t)
\left\|
s_\theta(X_t,t)
-
s_t(X_t\mid X_0,X_1)
\right\|^2
\Big].
\end{aligned}
\label{eq:sf2m-loss}
\end{equation}
By the marginalization and conditional regression theorems, the population minimizers satisfy
\begin{equation}
v_t^\circ(x)
=
\mathbb{E}
\left[
v_t^\circ(x\mid X_0,X_1)
\mid X_t=x
\right],
\qquad
s_t(x)
=
\mathbb{E}
\left[
s_t(x\mid X_0,X_1)
\mid X_t=x
\right],
\label{eq:sf2m-marginals}
\end{equation}
where the posterior weighting is induced jointly by the entropic coupling and the Brownian bridges.

The learned probability-flow velocity and score recover the forward drift of the stochastic process through
\begin{equation}
b_t(x)
=
v_t^\circ(x)
+
\frac{\nu^2}{2}s_t(x).
\label{eq:sf2m-forward-drift}
\end{equation}
Consequently, the SDE
\begin{equation}
\mathrm{d}X_t
=
b_t(X_t)\,\mathrm{d}t
+
\nu\,\mathrm{d}W_t
\label{eq:sf2m-sde}
\end{equation}
and the probability-flow ODE
\begin{equation}
\mathrm{d}X_t
=
v_t^\circ(X_t)\,\mathrm{d}t
\label{eq:sf2m-pfode}
\end{equation}
have the same marginal distributions. The former recovers the stochastic dynamics, whereas the latter provides a deterministic representation of the same marginal probability path.

The reason that this construction solves the Schr\"odinger bridge problem follows from the KL disintegration
\begin{equation}
\KL(\mathbb{P}\Vert\mathbb{Q})
=
\KL(\mathbb{P}_{01}\Vert\mathbb{Q}_{01})
+
\int
\KL(
\mathbb{P}^{x_0x_1}
\Vert
\mathbb{Q}^{x_0x_1}
)
\,
\mathbb{P}_{01}(\mathrm{d}x_0,\mathrm{d}x_1).
\label{eq:sf2m-kl-disintegration}
\end{equation}
The first term is minimized by the entropic OT coupling \(\pi^\star_{\nu^2}\), while the second term is minimized to zero by choosing \(\mathbb{P}^{x_0x_1}=\mathbb{Q}^{x_0x_1}\), namely, the Brownian bridge. Therefore, the optimal path measure is exactly
\begin{equation}
\mathbb{P}^\star
=
\int
\mathbb{Q}^{x_0x_1}
\,
\pi^\star_{\nu^2}
(\mathrm{d}x_0,\mathrm{d}x_1).
\label{eq:sf2m-optimal-mixture}
\end{equation}
SF2M uses precisely the optimal endpoint coupling \eqref{eq:sf2m-coupling} and conditional bridge \eqref{eq:sf2m-conditional-path}. Its regression objectives recover the probability-flow velocity and score of the already characterized optimal mixture \(\mathbb{P}^\star\). Hence, under exact population coupling and population regression, the reconstructed dynamics generates the Schr\"odinger bridge.

This example again illustrates the complementary roles of coupling and conditional path. The entropic OT coupling determines how endpoint states are paired, while the Brownian bridge specifies the stochastic dynamics conditioned on each pair. Replacing either component by a different construction may still produce a stochastic process whose marginals match \(\mu_0\) and \(\mu_1\), but it is no longer guaranteed to minimize \(\KL(\mathbb{P}\Vert\mathbb{Q})\).

\subsection{Variants through alternative conditional paths}
OT-CFM and SF2M illustrate two canonical constructions: an optimal transport coupling combined with linear displacement paths, and an entropic coupling combined with Brownian bridges. More generally, both the reference dynamics and the conditional geometry can be modified to encode different assumptions on the intermediate evolution.

Generalized Schr\"odinger bridge matching introduces more general reference dynamics and state-dependent costs \cite{Liu2024GSBM}. Metric Flow Matching replaces Euclidean straight lines by paths adapted to a learned data geometry \cite{Kapusniak2024MetricFM}, while mvOU-OTFM uses a non-equilibrium Ornstein--Uhlenbeck reference process \cite{ZhangStumpf2025mvOU}. Curly-FM further introduces a nonzero reference drift to represent rotational, cyclic, and other non-gradient dynamics \cite{Petrovic2025CurlyFM}.

These methods demonstrate that the conditional path is a flexible modeling component rather than a fixed interpolation rule. Once a coupling and a tractable family of conditional paths are specified, the marginalization theorem still yields a valid population-level flow. However, the resulting intermediate dynamics and its variational interpretation depend on whether the selected coupling and conditional paths are consistent with a particular transport or bridge problem.

\section{Unbalanced simulation-free solvers}
\label{sec:unbalanced}

The balanced constructions discussed above assume that the total mass of the population is conserved. For single-cell dynamics, however, proliferation and apoptosis require a source term in the continuity or Fokker--Planck equation, as in \eqref{eq:continuity with source} and \eqref{eq:FPK with source}. A simulation-free solver must therefore account not only for the motion of cells but also for their time-dependent mass variation. This introduces an additional design problem: besides choosing which endpoint states are coupled and how their positions evolve, one must also specify how mass changes along each conditional path.

Existing unbalanced flow matching methods can be understood as a progressive refinement of these components. The earliest approaches introduce unbalancedness only through a static endpoint coupling, while retaining mass-preserving conditional paths. Subsequent methods explicitly prescribe conditional position and mass paths and regress both velocity and growth. Geometry-consistent methods go one step further by deriving the endpoint object and the conditional paths from the same dynamic UOT geometry. For WFR, this construction is analytic and exact; for more general growth penalties, the elementary geometry must instead be learned or numerically approximated. Stochastic and branching methods further extend the learned marginal quantities to include diffusion, scores, and discrete birth--death events, whereas mean-flow methods seek to remove numerical simulation also at inference time.

Accordingly, this section reviews the methods through the two flexible components identified in the preceding section: the endpoint coupling and the conditional path, and asks how faithfully each construction represents the target unbalanced dynamics. The main progression is: endpoint-level unbalancedness \(\longrightarrow \) explicit velocity + growth \(\longrightarrow\) geometry-consistent WFR \(\longrightarrow\) General UOT geometry,  followed by extensions toward stochastic branching dynamics and simulation-free inference.

\subsection{Endpoint-level unbalancedness}

The most direct way to incorporate unbalancedness into flow matching is to modify only the endpoint coupling. Let \(\gamma^\star\in\mathcal{M}_+(\mathcal{X}^2)\) be a solution of the static UOT problem \eqref{UOT}, and denote its two marginals by
\begin{equation}
\gamma_0^\star(x)
=
\int_{\mathcal{X}}
\gamma^\star(x,y)\,\mathrm{d}y,
\qquad
\gamma_1^\star(y)
=
\int_{\mathcal{X}}
\gamma^\star(x,y)\,\mathrm{d}x.
\end{equation}
Unlike a balanced OT coupling, these marginals need not coincide with \(\mu_0\) and \(\mu_1\). The marginal penalties allow the coupling to downweight or leave unmatched cells whose transportation would be too expensive. Thus, static UOT determines which portions of the two populations should be regarded as transportable parts.

UOT-FM incorporates this endpoint reweighting into OT-CFM \cite{Eyring2024UOTFM}. Let
\begin{equation}
M^\star
=
\gamma^\star(\mathcal{X}^2),
\qquad
q^\star(x_0,x_1)
=
\frac{\gamma^\star(x_0,x_1)}{M^\star}
\label{eq:uot-fm-normalized-coupling}
\end{equation}
be the normalized sampling distribution over matched endpoint pairs. Conditioned on
\((x_0,x_1)\sim q^\star\), UOT-FM can use the same mass-preserving displacement path as OT-CFM,
\begin{equation}
\rho_t(x\mid x_0,x_1)
=
\delta_{(1-t)x_0+tx_1}(x),
\qquad
v_t(x\mid x_0,x_1)
=
x_1-x_0.
\label{eq:uot-fm-conditional-path}
\end{equation}
The corresponding conditional flow-matching loss is
\begin{equation}
\mathcal{L}_{\mathrm{UOT\text{-}FM}}(\theta)
=
\mathbb{E}_{\substack{
t\sim\mathcal{U}[0,1],\\
(X_0,X_1)\sim q^\star}}
\left\|
v_\theta\big((1-t)X_0+tX_1,t\big)
-
(X_1-X_0)
\right\|^2.
\label{eq:uot-fm-loss}
\end{equation}

The resulting marginal path is
\begin{equation}
\bar{\rho}_t
=
\big((1-t)\operatorname{pr}_0
+t\operatorname{pr}_1\big)_{\#}q^\star.
\label{eq:uot-fm-marginal-path}
\end{equation}
Its endpoint distributions are the normalized marginals of the UOT coupling,
\begin{equation}
\bar{\rho}_0
=
\frac{\gamma_0^\star}{M^\star},
\qquad
\bar{\rho}_1
=
\frac{\gamma_1^\star}{M^\star}.
\label{eq:uot-fm-reweighted-endpoints}
\end{equation}
By the marginalization theorem, the learned marginal velocity generates this path through
\begin{equation}
\partial_t\bar{\rho}_t
+
\nabla\cdot(\bar{\rho}_t v_t)
=
0.
\label{eq:uot-fm-balanced-dynamics}
\end{equation}
Equivalently, if the unnormalized coupling \(\gamma^\star\) is used directly, the resulting measure path has constant total mass \(M^\star\) and still satisfies a continuity equation without a source term. Equations \eqref{eq:uot-fm-marginal-path}--\eqref{eq:uot-fm-balanced-dynamics} therefore make the limitation of endpoint-only unbalancedness explicit.

Consequently, the unbalancedness of UOT-FM lies entirely in the selection and reweighting of endpoint mass. It learns the motion of the matched subpopulations, but it does not learn a time-dependent growth rate \(g_t(x)\), nor does it model how mass varies between the two observations. In particular,
\begin{equation}
\text{static UOT coupling}
+
\text{mass-preserving conditional paths}
\end{equation}
produces a balanced flow between reweighted endpoint measures, rather than a solution of
\begin{equation}
\partial_t\rho_t+\nabla\cdot(\rho_t v_t)=g_t\rho_t.
\end{equation}
Thus, UOT-FM is endpoint-unbalanced but dynamically mass-preserving.

Static marginal relaxation can identify which cells should be matched and can improve robustness to outliers or population mismatch, but it does not by itself explain when, where, or at what rate mass is created or destroyed. The next step is therefore to equip each conditional path with both a position interpolation and a mass interpolation, and to learn the corresponding velocity and growth fields jointly.

\subsection{Explicit velocity--growth paths}
Velocity-Growth Flow Matching (VGFM) goes one step further by explicitly constructing mass-varying conditional paths and jointly learning the velocity and growth fields \cite{Wang2025VGFM}. VGFM starts from a semi-relaxed optimal transport problem,
\begin{equation}
\pi^\star
=
\operatorname*{arg\,min}_{\pi\geq0}
\left\{
\int_{\mathcal{X}^2}
\|x_1-x_0\|^2
\,\pi(\mathrm{d}x_0,\mathrm{d}x_1)
+
\tau
\KL(\operatorname{pr}_{0\#}\pi\Vert\mu_0)
\right\},
\qquad
\operatorname{pr}_{1\#}\pi=\mu_1.
\label{eq:vgfm-srot}
\end{equation}
The target marginal is imposed exactly, whereas the source marginal is allowed to change. Denote the relaxed source marginal by
\[
\widehat{\mu}_0=\operatorname{pr}_{0\#}\pi^\star.
\]
The ratio between \(\widehat{\mu}_0\) and \(\mu_0\) is then interpreted as the amount of growth or decay required for each source state.

For an endpoint pair \(z=(x_0,x_1)\) sampled from the semi-relaxed coupling, VGFM prescribes a linear position path together with a mass-interpolation path,
\begin{equation}
X_t(z)=(1-t)x_0+tx_1,
\qquad
m_t(z)=a(x_0)^t,
\qquad
a(x_0)=
\frac{\widehat{\mu}_0(x_0)}{\mu_0(x_0)}.
\label{eq:vgfm-path}
\end{equation}
The corresponding conditional velocity and growth targets are
\begin{equation}
v_t(x\mid z)=x_1-x_0,
\qquad
g_t(x\mid z)=\partial_t\log m_t(z)=\log a(x_0).
\label{eq:vgfm-targets}
\end{equation}
Thus, the prescribed construction \eqref{eq:vgfm-path}--\eqref{eq:vgfm-targets} specifies both how a cell moves and how its associated mass changes.

VGFM initializes two neural fields through a joint conditional matching objective,
\begin{equation}
\mathcal{L}_{\mathrm{VGFM}}
=
\mathbb{E}
\left[
\left\|v_\theta(X_t,t)-(X_1-X_0)\right\|^2
+
\left|g_\phi(X_t,t)-\log a(X_0)\right|^2
\right],
\label{eq:vgfm-loss}
\end{equation}
and then applies a NeuralODE based post-training refinement.

(\ref{eq:vgfm-loss}) differs from the unbalanced flow matching loss only a mass-weighting factor. Without this mass-weighting factor, the optimal marginal fields are now
\begin{equation}
v_t(x)
=
\frac{\int \tilde{\rho}_t(x\mid z)v_t(x\mid z)q(z)\dd z}
     {\int \tilde{\rho}_t(x\mid z)q(z)\dd z},\quad 
g_t(x)
=
\frac{\int \tilde{\rho}_t(x\mid z)g_t(x\mid z)q(z)\dd z}
     {\int \tilde{\rho}_t(x\mid z)q(z)\dd z}
\end{equation}
instead of 
\begin{equation}
v_t(x)
=
\frac{\int \rho_t(x\mid z)v_t(x\mid z)q(z)\dd z}
     {\rho_t(x)},\quad 
g_t(x)
=
\frac{\int \rho_t(x\mid z)g_t(x\mid z)q(z)\dd z}
     {\rho_t(x)}.
\end{equation}
The latter generates the target marginal dynamics which connects \(\mu_0,\mu_1\). In contrast, without the NeuralODE style post-training, the former does not. By post-training, the learned marginal fields are trained to match the boundary measures.

Hence, VGFM tries to construct an explicitly mass-varying population dynamics connecting the original source and target measures, rather than merely a balanced flow between reweighted endpoints. It represents an important intermediate step between endpoint-level unbalanced matching and geometry-consistent dynamic UOT. It explicitly learns a growth rate and proposes an early version for unbalanced flow matching. 

\subsection{WFR geometry consistent unbalanced matching}

WFR-FM fills the gap. Both the endpoint object and the conditional position--mass paths are derived from the same dynamic transport geometry \cite{Peng2026WFRFM}. Its construction combines the dynamic action \eqref{eq:WFR-action}, the static representation \eqref{static WFR}, and the Dirac geometry \eqref{dirac WFR}, and can be summarized as
\begin{equation*}
\text{optimal WFR semi-coupling}
+
\text{WFR travelling Dirac}
=
\text{dynamic WFR}.
\end{equation*}

Let \((\gamma_0^\star,\gamma_1^\star)\) be an optimal semi-coupling of the static WFR problem \eqref{static WFR}. For each endpoint pair \(z=(x_0,x_1)\), the two quantities \(\gamma_0^\star(x_0,x_1)\) and \(\gamma_1^\star(x_0,x_1)\) represent, respectively, the mass leaving \(x_0\) and the mass arriving at \(x_1\). Unlike an ordinary coupling, the two masses need not be equal.

WFR-FM samples endpoint pairs according to \(\gamma_0^\star\) and assigns to each pair the relative terminal mass
\begin{equation}
m_0(z)=1,
\qquad
m_1(z)
=
\frac{\gamma_1^\star(x_0,x_1)}
     {\gamma_0^\star(x_0,x_1)}.
\label{eq:wfrfm-boundary-mass}
\end{equation}
It then chooses
\begin{equation}
\rho_t(x\mid z)
=
m_t(z)\delta_{X_t(z)}(x),
\label{eq:wfrfm-travelling-dirac}
\end{equation}
where \((X_t(z),m_t(z))\) is the travelling Dirac solving the dynamic WFR problem between \(\delta_{x_0}\) and \(m_1(z)\delta_{x_1}.\) In particular, its conditional velocity and growth rate are
\begin{equation}
v_t(x\mid z)=\dot X_t(z),
\qquad
g_t(x\mid z)=\frac{\dot m_t(z)}{m_t(z)}.
\label{eq:wfrfm-conditionals}
\end{equation}
The travelling Dirac \eqref{eq:wfrfm-travelling-dirac} therefore provides the analytic conditional targets \eqref{eq:wfrfm-conditionals} for the quadratic WFR penalty.

The corresponding marginal measure path is the superposition
\begin{equation}
\rho_t
=
\int_{\mathcal{X}^2}
m_t(x_0,x_1)
\delta_{X_t(x_0,x_1)}
\,
\gamma_0^\star(x_0,x_1)\mathrm{d}x_0\mathrm{d}x_1.
\label{eq:wfrfm-marginal-path}
\end{equation}
The semi-coupling constraints and
\eqref{eq:wfrfm-boundary-mass} imply
\begin{equation}
\rho_0=\mu_0,
\qquad
\rho_1=\mu_1.
\end{equation}
By the unbalanced marginalization theorem, the posterior averages of the conditional velocity and growth rate generate this path through
\begin{equation}
\partial_t\rho_t+\nabla\cdot(\rho_t v_t)=g_t\rho_t.
\label{eq:wfrfm-marginal-pde}
\end{equation}

More importantly, this construction recovers not only a feasible mass-varying interpolation, but the optimal dynamic WFR path. Since each travelling Dirac is itself a WFR geodesic, its conditional action equals the Dirac-to-Dirac WFR cost:
\begin{equation}
\int_0^1
\frac{1}{2}\left[
\|\dot X_t(z)\|^2
+
\delta^2
\left|
\frac{\dot m_t(z)}{m_t(z)}
\right|^2
\right]
m_t(z)\,\mathrm{d}t
=
\WFR_\delta^2
\left(
\delta_{x_0},
m_1(z)\delta_{x_1}
\right).
\label{eq:wfrfm-dirac-action}
\end{equation}
Integrating these optimal elementary costs with respect to
\(\gamma_0^\star\) gives
\begin{equation}
\int_{\mathcal{X}^2}
\WFR_\delta^2
\left(
\gamma_0^\star(x_0,x_1)\delta_{x_0},
\gamma_1^\star(x_0,x_1)\delta_{x_1}
\right)
\,\mathrm{d}x_0\mathrm{d}x_1
=
\WFR_\delta^2(\mu_0,\mu_1),
\label{eq:wfrfm-static-cost}
\end{equation}
because the semi-coupling is optimal for the static WFR formulation.

On the other hand, the marginal velocity and growth are conditional expectations of their elementary counterparts. By convexity of the quadratic action,
\begin{equation}
\begin{aligned}
\int_0^1\int_{\mathcal{X}}
\frac{1}{2}\left[
\|v_t(x)\|^2+\delta^2g_t^2(x)
\right]\rho_t(x)\,\mathrm{d}x\,\mathrm{d}t
\leq
\WFR_\delta^2(\mu_0,\mu_1).
\end{aligned}
\label{eq:wfrfm-action-upper}
\end{equation}
Since \((\rho_t,v_t,g_t)\) is a feasible path connecting \(\mu_0\) and \(\mu_1\), the dynamic WFR variational formulation gives the reverse inequality. Therefore,
\begin{equation}
\int_0^1\int_{\mathcal{X}}
\frac{1}{2}\left[
\|v_t(x)\|^2+\delta^2g_t^2(x)
\right]\rho_t(x)\,\mathrm{d}x\,\mathrm{d}t
=
\WFR_\delta^2(\mu_0,\mu_1),
\label{eq:wfrfm-exactness}
\end{equation}
and the induced marginal dynamics is a dynamic WFR geodesic.

This is the fundamental difference between WFR-FM and the preceding methods. UOT-FM uses an unbalanced endpoint coupling but retains mass-preserving conditional paths, while VGFM prescribes a convenient mass interpolation without proving that it minimizes a dynamic UOT action. In WFR-FM, by contrast, the semi-coupling and the travelling Dirac are the static and elementary dynamic components of the same WFR geometry. Their superposition therefore recovers the dynamic WFR solution, rather than merely an endpoint-consistent flow with an explicit growth field.

\subsection{General dynamic UOT flow}

WFR-FM shows that the dynamic UOT problem \eqref{eq:uot-action}--\eqref{eq:continuity with source} can be solved by combining an optimal semi-coupling with optimal travelling-Dirac paths. This principle is not restricted to the quadratic WFR penalty. For a broad class of convex growth penalties \(\Psi\), define the elementary cost between two weighted Diracs by
\begin{equation}
C_d(m_0,m_1)
=
\inf_{X,m}
\int_0^1
\frac{1}{2}
\left[
\|\dot X_t\|^2+
\Psi\left(\frac{\dot m_t}{m_t}\right)
\right]m_t\,\mathrm{d}t,
\label{eq:sudo-dirac-cost}
\end{equation}
subject to
\[
X_0=x_0,\quad X_1=x_1,\qquad
m(0)=m_0,\quad m(1)=m_1,
\qquad d=\|x_1-x_0\|.
\]
The minimizer is the travelling Dirac \(m_t\delta_{X_t}\), which specifies the optimal conditional position and mass path for this endpoint pair.

Under suitable convexity and bounded-domain assumptions, the elementary problem \eqref{eq:sudo-dirac-cost} yields a Dirac cost that is positively homogeneous and subadditive in the boundary masses. The dynamic UOT problem then admits the static semi-coupling formulation
\begin{equation}
\operatorname{UDOT}_{\Psi}(\mu_0,\mu_1)
=
\inf_{(\gamma_0,\gamma_1)\in\Gamma(\mu_0,\mu_1)}
\int_{\mathcal{X}^2}
C_{\|x-y\|}
\big(
\gamma_0(x,y),\gamma_1(x,y)
\big)
\,\mathrm{d}x\,\mathrm{d}y.
\label{eq:sudo-static-form}
\end{equation}
Consequently, the static representation \eqref{eq:sudo-static-form} reconstructs the optimal dynamic UOT path by sampling endpoint pairs from the optimal semi-coupling and superposing the corresponding optimal travelling Diracs. The conditional velocities and growth rates are
\begin{equation}
v_t(x\mid z)=\dot X_t(z),
\qquad
g_t(x\mid z)=\frac{\dot m_t(z)}{m_t(z)}.
\end{equation}
Their marginalization produces fields satisfying
\begin{equation}
\partial_t\rho_t+\nabla\cdot(\rho_t v_t)=g_t\rho_t.
\end{equation}
Since every conditional path minimizes the elementary dynamic UOT action and the semi-coupling minimizes the sum of the corresponding Dirac costs, the induced marginal path attains the global dynamic UOT value. Conditional unbalanced flow matching can therefore recover the optimal marginal velocity and growth fields.

The difficulty is that, for a general \(\Psi\), the travelling Dirac usually has no closed-form solution. SUDO \cite{Ying2026SUDO} addresses this problem by learning a path model for the elementary position and mass trajectories. A second, and more fundamental, difficulty concerns the semi-coupling. For WFR, the special quadratic Dirac cost can be reformulated as an entropy-transport problem with KL marginal penalties, allowing the coupling to be computed efficiently by generalized Sinkhorn scaling. For a general growth penalty, the induced cost \(C_d(m_0,m_1)\) does not generally admit such an entropy-transport representation. The corresponding semi-coupling problem therefore cannot be solved as efficiently as before. Though it can always be solved by algorithms like projected gradient descent, a general efficient solver is still missing.

Finally, travelling Diracs and stochastic conditional bridges represent two fundamentally different constructions of conditional dynamics. A travelling Dirac describes a deterministic weighted particle whose position and mass evolve continuously, whereas a stochastic bridge is a path-space distribution describing diffusion and possibly random birth--death events conditioned on its endpoints. The deterministic static--dynamic decomposition used by SUDO therefore does not directly provide a solver for regularized UOT or unbalanced Schr\"odinger bridge problems. Establishing an analogous decomposition, and learning the corresponding conditional stochastic bridges for general RUOT, remains an open problem.

\subsection{Approximating the branching Schr\"odinger bridge}

The methods above describe deterministic finite-measure flows: cells follow a velocity field, while their continuously varying weights encode population growth and decay. USB extends this framework to stochastic motion and microscopic birth--death events by combining unbalanced score matching with a branching Schr\"odinger bridge interpretation \cite{Ying2026USB}. Its construction can be summarized as
\begin{equation*}
\text{approximate RUOT semi-coupling}
+
\text{Poisson--Brownian conditional bridge}
\end{equation*}

The endpoint component is motivated by a Schr\"odinger bridge whose reference process is branching Brownian motion rather than ordinary Brownian motion, while its RUOT relaxation follows the stochastic source dynamics \eqref{eq:ruot-action}--\eqref{eq:FPK with source}. The exact endpoint semi-coupling of this branching bridge is intractable. USB therefore replaces it by the semi-coupling of a corresponding RUOT relaxation and, in practice, further approximates the latter by a tractable WFR semi-coupling. Thus, unlike WFR-FM and the idealized construction of SUDO, the coupling used by USB is an approximation to the endpoint object of the target branching bridge.

For each pair of weighted endpoints, USB introduces a tractable Poisson--Brownian conditional bridge. Spatial states follow a Brownian bridge, while the mass is interpolated linearly in log scale, motivated as a continuous-mass limit of a conditioned Poisson birth--death process. Though an exact endpoint-conditioned realization of the full branching process is hard to realize, this can be understood as a weak conditional measure path inspired by branching Brownian motion.

Given the approximate semi-coupling and Poisson--Brownian bridge, USB applies the conditional score--flow--growth regression in \eqref{eq:CUSM loss}. The learned fields support two inference modes. In continuous inference, particles follow the learned SDE and carry continuously evolving mass weights. In branching inference, their positions follow the same stochastic dynamics, but mass variation is represented by discrete events: a positive learned growth rate induces division, whereas a negative rate induces death. The latter provides a particle-level branching interpretation that is absent from continuous weighted-particle methods.

\subsection{Simulation-free inference}

Most flow-matching methods are simulation-free only during training. After learning velocity and growth fields, inference still requires numerical integration,
\begin{equation*}
\dot X_t=v_\theta(X_t,t),
\qquad
\dot m_t=g_\theta(X_t,t)m_t.
\end{equation*}
The inference cost therefore grows with the number of particles and ODE steps, which becomes a bottleneck when the trained model must be queried repeatedly across many conditions.

WFR-MFM addresses this limitation through unbalanced mean flow matching \cite{Geng2025MeanFlow,Wang2026WFRMFM}. Instead of predicting only instantaneous velocity and growth, it learns finite-interval mean displacement and mean mass growth. Given a state and an interval \((t,T)\), these mean fields directly predict the accumulated change from time \(t\) to time \(T\). The terminal position and mass can consequently be obtained by a single network evaluation, without resolving the intermediate ODE trajectory. WFR-MFM combines this mean-flow parameterization with the same WFR semi-coupling and travelling-Dirac geometry used by WFR-FM, leading to a simulation-free inference version of WFR-FM.

\section{Orthogonal extensions}
\label{sec:extensions}

The preceding sections organize simulation-free solvers mainly through their transport geometry, endpoint coupling, and conditional paths. Several nearby developments also modify different components of this construction. We summarize them briefly.

A first direction is to consider more complex underlying spaces. The same construction principle of WFR-FM can also be extended to discrete state spaces by replacing continuous velocity fields with transition rates. WFR-DFM studied how dynamic WFR can be defined on a discrete space, and proved a multiscale consistency of its dynamics. The resulting discrete WFR problem can be then used to model atlas size single-cell dynamics at more coarse resolution such as cell-type level \cite{Ying2026WFRDFM}. Other researchers also tried to extend simulation-free Schr\"odinger bridge from Euclidean spaces to general manifolds \cite{Li2026}. Though OT and related extensions are widely studied on general metric spaces, their dynamic formulations are mostly defined on Euclidean space. It will be an interesting direction to extend these dynamic forms into more general spaces.

A second direction concerns global temporal consistency. Most methods reviewed above solve consecutive pairs of snapshots independently, so their couplings and conditional paths need not arise from a single globally consistent process. MMFM instead couples several observation times and conditions through multi-marginal conditional paths \cite{Rohbeck2025MMFM}, while MMSFM extends this idea to stochastic dynamics and irregular observation times \cite{Lee2025MMSFM}. Related methods introduce momentum variables or spline-based conditional paths to impose higher-order temporal smoothness \cite{Theodoropoulos2025MomentumSB,Rathod2026SplineFlow}. From the simulation-free perspective, the main difficulty is no longer the regression step, but constructing a tractable multi-marginal coupling and conditional path from which all intermediate conditional targets can be sampled. These methods therefore replace pairwise endpoint couplings by a global temporal coupling and replace independently stitched bridges by conditional paths defined across several times.

A third direction modifies the state representation or the geometry of the conditional path. Joint representation--dynamics methods seek a latent space in which transport paths become simpler, and CellStream combines such representation learning with unbalanced population dynamics \cite{Ling2025CellStream}. This improves interpolation in high-dimensional count data. 

Another emerging direction is to incorporate memory effects into the learned dynamics. In biological systems, cellular dynamics may depend on both  current and past cell states. Delay Flow Matching \cite{zhao2026delay}  incorporates such history dependence into the velocity field through delay differential equations and has been applied to single-cell trajectory inference. Another koopman operator based related approach, KoopCell \cite{lu2026koopcell}, learns linear latent dynamics from distribution snapshots through a weak formulation of  the continuity equation. Its extension, KoopCell-M, further incorporates non-Markovian memory to model developmental  branching.

Additional biological information can enter through the coupling, conditioning variable, or field parameterization. ContextFlow modifies endpoint correspondence using spatial or cell-cell communication information \cite{Rathod2025ContextFlow}; MUST-FM introduces multiscale annotations into transition supervision, and develops a faster semi-coupling construction algorithm \cite{Peng2026MUSTFM}. These additions can resolve ambiguities that cannot be identified from expression marginals alone, while retaining simulation-free regression once the enriched coupling and conditional paths are available. MetaFM instead conditions the learned field on the initial population, allowing one model to be amortized across several source distributions \cite{Atanackovic2025MetaFM}, whereas Wasserstein Flow Matching treats the evolving state itself as a distribution \cite{Haviv2025WFM}. Population dependent models such as CytoBridge pose a stronger challenge: when the velocity or growth field depends on the current marginal distribution, conditional targets can no longer be computed from an endpoint pair alone and require a batch or population level approximation of the intermediate measure \cite{Zhang2025CytoBridge}. The marginalization theorem will fail under this situatio. To tackle with this difficulty, a recent attempt is to explicitly model interactions through pairs of conditional path. TP-DATE introduces travelling-pair flow matching for dynamic quadratic-form optimal transport, where interacting two-particle conditional paths, the travelling pairs, are marginalized into a single-particle velocity field, enabling simulation-free learning of structure-aware dynamics \cite{Ying2026DynamicGW}. However, how to build simulation-free solvers for these population dependent models remains an open question.

\section{Discussion and outlook}
\label{sec:conclusion}

Flow matching is an efficient simulation-free paradigm for learning population-level dynamics from snapshots. The dynamics are selected primarily through two modeling choices: the endpoint coupling or semi-coupling, and the conditional paths assigned to each endpoint pair. The former determines which elementary dynamics are mixed and with what weight, and the latter determines how each component moves, diffuses, or changes mass. Marginalization theorems and regression then provide a tractable simulation-free procedure for learning the resulting marginal fields.

This viewpoint suggests a hierarchy for interpreting optimal transport-based trajectory inference methods. Matching the observed marginal measures is weaker than minimizing a specified dynamic action. An OT or UOT coupling does not imply that the induced dynamics solve dynamic OT or UOT. Stronger guarantees of dynamic optimality require the coupling and conditional paths to be compatible with the same variational formulation. This compatibility leads to the pairings of optimal couplings with displacement paths, entropic couplings with Brownian bridges, and WFR semi-couplings with travelling Diracs.

For the construction of new simulation-free solvers, the resulting principle is relatively direct. One first seeks a tractable static problem associated with the target dynamic formulation, and then determines whether the corresponding elementary conditional dynamics and coupling are available analytically, or can be solved numerically. The required marginalization theorem and conditional loss function should be established. In particular, simulation-free training and simulation-free inference are separate properties. Most matching methods avoid trajectory integration only during training. To be more efficient at the inference stage, one may also consider meanflow style algorithms.

Several questions remain open. For general dynamic UOT, it is not yet fully understood which growth penalties admit an exact and tractable semi-coupling formulation, nor how errors in learned travelling Dirac paths propagate to costs, couplings, fields, and generated measures. For RUOT and branching Schr\"odinger bridges, exact endpoint objects and conditional stochastic bridges remain difficult to obtain, so current methods rely on relaxations or approximations. Multi-time data call for globally consistent couplings rather than independently composed pairwise solutions. Joint learning of latent representations and dynamics, as well as population-dependent dynamics further raise questions of identifiability. Also, how to build simulation-free solvers for non-linear variants of continuity equation constrained dynamics (e.g. population-dependent) where marginalization theorem may be difficult to establish is also an interesting direction. 

\section*{Acknowledgments}
This work was supported by the National Natural Science Foundation of China (NSFC No. 12225102 to L.Z.,
8206100646 to P.Z., T2321001 to P.Z. \& L.Z., and 12288101
to P.Z. \& L.Z.) and the National Key R\&D Program of
China No.2024YFA0919500 to L.Z.


\ExplSyntaxOn
\seq_new:N \l__fas_items_seq
\seq_new:N \l__fas_order_seq
\tl_new:N  \l__fas_name_tl
\NewDocumentCommand \RefSortAs { m } { }
\cs_new:Npn \__fas_hint:w \RefSortAs #1 #2 \q_stop { #1 }
\cs_new:Npn \__fas_first:w #1 , #2 \q_stop { \tl_to_str:n {#1} }
\cs_new_protected:Npn \__fas_add:w #1 #2 \q_stop
  {
    \tl_set:Nn \l__fas_name_tl {#2}
    \tl_trim_spaces:N \l__fas_name_tl
    \exp_args:NV \tl_if_head_eq_meaning:nNTF \l__fas_name_tl \RefSortAs
      {
        \tl_set:Nx \l__fas_name_tl
          { \exp_after:wN \__fas_hint:w \l__fas_name_tl \q_stop }
      }
      {
        \tl_set:Nx \l__fas_name_tl { \__fas_first:w #2 , \q_stop }
        \regex_replace_all:nnN { \x{7E} } { \x{20} } \l__fas_name_tl
        \regex_replace_once:nnN
          { (?: \s+ and \s+ | \s+ et \s+ al \. ) .* \Z }
          { } \l__fas_name_tl
        \regex_replace_once:nnN
          { \A \s* (?: [A-Za-z] \. (?: \- [A-Za-z] \. )? \s* )+ }
          { } \l__fas_name_tl
      }
    \regex_replace_all:nnN { [^A-Za-z] } { } \l__fas_name_tl
    \seq_put_right:Nx \l__fas_order_seq
      {
        { \str_lowercase:f { \l__fas_name_tl } }
        { \exp_not:n { \bibitem {#1} #2 } }
      }
  }
\NewDocumentEnvironment { FirstAuthorBibliography } { m +b }
  {
    \seq_clear:N \l__fas_order_seq
    \seq_set_split:Nnn \l__fas_items_seq { \bibitem } {#2}
    \seq_pop_left:NN \l__fas_items_seq \l_tmpa_tl
    \seq_map_inline:Nn \l__fas_items_seq { \__fas_add:w ##1 \q_stop }
    \seq_sort:Nn \l__fas_order_seq
      {
        \str_compare:eNeTF { \use_i:nn ##1 } > { \use_i:nn ##2 }
          { \sort_return_swapped: } { \sort_return_same: }
      }
    
  }
  { }
\ExplSyntaxOff

\begin{FirstAuthorBibliography}{99}

\bibitem{Atanackovic2025MetaFM}
L. Atanackovic, X. Zhang, B. Amos, M. Blanchette, L. J. Lee,
Y. Bengio, A. Tong, and K. Neklyudov,
\emph{Meta flow matching: Integrating vector fields on the Wasserstein
manifold},
in: International Conference on Learning Representations, 2025.

\bibitem{BaradatLavenant2021}
A. Baradat and H. Lavenant,
\emph{Regularized unbalanced optimal transport as entropy minimization
with respect to branching Brownian motion},
arXiv:2111.01666, 2021.

\bibitem{BenamouBrenier2000}
J.-D. Benamou and Y. Brenier,
\emph{A computational fluid mechanics solution to the
Monge--Kantorovich mass transfer problem},
Numer. Math., 84:375--393, 2000.

\bibitem{Bergen2020scVelo}
V. Bergen, M. Lange, S. Peidli, F. A. Wolf, and F. J. Theis,
\emph{Generalizing RNA velocity to transient cell states through
dynamical modeling},
Nat. Biotechnol., 38:1408--1414, 2020.

\bibitem{Bunne2024OTPrimer}
C. Bunne, G. Schiebinger, A. Krause, A. Regev, and M. Cuturi,
\emph{Optimal transport for single-cell and spatial omics},
Nat. Rev. Methods Primers, 4:58, 2024.

\bibitem{Chen2016OTSB}
Y. Chen, T. T. Georgiou, and M. Pavon,
\emph{On the relation between optimal transport and Schr\"odinger
bridges: A stochastic control viewpoint},
J. Optim. Theory Appl., 169:671--691, 2016.

\bibitem{Chen2018NeuralODE}
R. T. Q. Chen, Y. Rubanova, J. Bettencourt, and D. Duvenaud,
\emph{Neural ordinary differential equations},
Adv. Neural Inform. Process. Syst., 31, 2018.

\bibitem{Chen2022FBSDE}
T. Chen, G.-H. Liu, and E. A. Theodorou,
\emph{Likelihood training of Schr\"odinger bridge using
forward-backward SDEs theory},
in: International Conference on Learning Representations, 2022.

\bibitem{Chen2022VanishingSB}
Y. Chen, T. T. Georgiou, and M. Pavon,
\emph{The most likely evolution of diffusing and vanishing particles:
Schr\"odinger bridges with unbalanced marginals},
SIAM J. Control Optim., 60:2016--2039, 2022.

\bibitem{Chizat2017Scaling}
L. Chizat, G. Peyr\'e, B. Schmitzer, and F.-X. Vialard,
\emph{Scaling algorithms for unbalanced transport problems},
Math. Comput., 87:2563--2609, 2018.

\bibitem{Chizat2018WFR}
L. Chizat, G. Peyr\'e, B. Schmitzer, and F.-X. Vialard,
\emph{An interpolating distance between optimal transport and
Fisher--Rao metrics},
Found. Comput. Math., 18:1--44, 2018.

\bibitem{Chizat2018UOT}
L. Chizat, G. Peyr\'e, B. Schmitzer, and F.-X. Vialard,
\emph{Unbalanced optimal transport: Dynamic and Kantorovich
formulations},
J. Funct. Anal., 274:3090--3123, 2018.

\bibitem{Chizat2022PathLangevin}
L. Chizat, S. Zhang, M. Heitz, and G. Schiebinger,
\emph{Trajectory inference via mean-field Langevin in path space},
Adv. Neural Inform. Process. Syst., 35:16731--16742, 2022.

\bibitem{3d-ot}
B. Dai, L. Yi, P. Wang, et al. \emph{3d-OT: a deep geometry-aware framework for heterogeneous slices alignment of spatial multi-omics}, Nat. Methods, 23:760--771, 2026.

\bibitem{DeBortoli2021}
V. De Bortoli, J. Thornton, J. Heng, and A. Doucet,
\emph{Diffusion Schr\"odinger bridge with applications to score-based
generative modeling},
Adv. Neural Inform. Process. Syst., 34:17695--17709, 2021.

\bibitem{DeBortoli2024SBFlow}
V. De Bortoli, I. Korshunova, A. Mnih, and A. Doucet,
\emph{Schr\"odinger bridge flow for unpaired data translation},
Adv. Neural Inform. Process. Syst., 37:103384--103441, 2024.

\bibitem{Eyring2024UOTFM}
L. Eyring, D. Klein, T. Uscidda, G. Palla, N. Kilbertus,
Z. Akata, and F. J. Theis,
\emph{Unbalancedness in neural Monge maps improves unpaired domain
translation},
in: International Conference on Learning Representations, 2024.

\bibitem{Geng2025MeanFlow}
Z. Geng, M. Deng, X. Bai, J. Z. Kolter, and K. He,
\emph{Mean flows for one-step generative modeling},
in: Advances in Neural Information Processing Systems, vol.~38, 2025.

\bibitem{Gushchin2024LightSB}
N. Gushchin, S. Kholkin, E. Burnaev, and A. Korotin,
\emph{Light and optimal Schr\"odinger bridge matching},
in: Proceedings of the 41st International Conference on Machine
Learning, PMLR 235, 2024.

\bibitem{Haghverdi2016DPT}
L. Haghverdi, M. B\"uttner, F. A. Wolf, F. Buettner, and F. J. Theis,
\emph{Diffusion pseudotime robustly reconstructs lineage branching},
Nat. Methods, 13:845--848, 2016.

\bibitem{Haviv2025WFM}
D. Haviv, A.-A. Pooladian, D. Pe'er, and B. Amos,
\emph{Wasserstein flow matching: Generative modeling over families of
distributions},
in: Proceedings of the 42nd International Conference on Machine
Learning, 2025.

\bibitem{Huguet2022MIOFlow}
G. Huguet, D. S. Magruder, A. Tong, O. Fasina, M. Kuchroo,
G. Wolf, and S. Krishnaswamy,
\emph{Manifold interpolating optimal-transport flows for trajectory
inference},
Adv. Neural Inform. Process. Syst., 35:29705--29718, 2022.

\bibitem{Jiang2024PISDE}
Q. Jiang and L. Wan,
\emph{A physics-informed neural SDE network for learning cellular
dynamics from time-series scRNA-seq data},
Bioinformatics, 40:ii120--ii127, 2024.

\bibitem{Kantorovich1958}
L. V. Kantorovich,
\emph{On the translocation of masses},
Manage. Sci., 5:1--4, 1958.

\bibitem{Kapusniak2024MetricFM}
K. Kapusniak, P. Potaptchik, T. Reu, L. Zhang, A. Tong,
M. Bronstein, A. J. Bose, and F. Di Giovanni,
\emph{Metric flow matching for smooth interpolations on the data
manifold},
Adv. Neural Inform. Process. Syst., 37:135011--135042, 2024.

\bibitem{Klein2024GENOT}
D. Klein, T. Uscidda, F. J. Theis, and M. Cuturi,
\emph{GENOT: Entropic (Gromov) Wasserstein flow matching with
applications to single-cell genomics},
Adv. Neural Inform. Process. Syst., 37:103897--103944, 2024.

\bibitem{Klein2025MOSCOT}
D. Klein, G. Palla, M. Lange, et al.,
\emph{Mapping cells through time and space with MOSCOT},
Nature, 638:1065--1075, 2025.

\bibitem{KoshizukaSato2023}
T. Koshizuka and I. Sato,
\emph{Neural Lagrangian Schr\"odinger bridge: Diffusion modeling for
population dynamics},
in: International Conference on Learning Representations, 2023.

\bibitem{LaManno2018}
G. La Manno et al.,
\emph{RNA velocity of single cells},
Nature, 560:494--498, 2018.

\bibitem{Lange2022CellRank}
M. Lange et al.,
\emph{CellRank for directed single-cell fate mapping},
Nat. Methods, 19:159--170, 2022.

\bibitem{Lavenant2024Theory}
H. Lavenant, S. Zhang, Y.-H. Kim, and G. Schiebinger,
\emph{Toward a mathematical theory of trajectory inference},
Ann. Appl. Probab., 34:428--500, 2024.

\bibitem{Lee2025MMSFM}
J. Lee, B. Moradijamei, and H. Shakeri,
\emph{Multi-marginal stochastic flow matching for high-dimensional
snapshot data at irregular time points},
in: Proceedings of the 42nd International Conference on Machine
Learning, 2025.

\bibitem{Leonard2014}
C. L\'eonard,
\emph{A survey of the Schr\"odinger problem and some of its connections
with optimal transport},
Discrete Contin. Dyn. Syst. A, 34:1533--1574, 2014.

\bibitem{Liero2016HK}
M. Liero, A. Mielke, and G. Savar\'e,
\emph{Optimal transport in competition with reaction: The
Hellinger--Kantorovich distance and geodesic curves},
SIAM J. Math. Anal., 48:2869--2911, 2016.

\bibitem{Liero2018}
M. Liero, A. Mielke, and G. Savar\'e,
\emph{Optimal entropy-transport problems and a new
Hellinger--Kantorovich distance between positive measures},
Invent. Math., 211:969--1117, 2018.

\bibitem{Li2026}
J. Li, Y. Sun, Z. Zhang, Z. Wang, and P. Zhou,
\emph{Simulation-free Schr\"odinger bridges on Riemannian manifolds},
arXiv preprint arXiv:2612.17103, 2026.

\bibitem{Ling2025CellStream}
Y. Ling, P. Zhang, Z. Zhang, and P. Zhou,
\emph{CellStream: Dynamical optimal transport informed embeddings for
reconstructing cellular trajectories from snapshots data},
Proc. AAAI Conf. Artif. Intell., 40(1):746--754, 2026.

\bibitem{Lipman2023FM}
Y. Lipman, R. T. Q. Chen, H. Ben-Hamu, M. Nickel, and M. Le,
\emph{Flow matching for generative modeling},
in: International Conference on Learning Representations, 2023.

\bibitem{Liu2024GSBM}
G.-H. Liu, Y. Lipman, M. Nickel, B. Karrer, E. A. Theodorou,
and R. T. Q. Chen,
\emph{Generalized Schr\"odinger bridge matching},
in: International Conference on Learning Representations, 2024.

\bibitem{gwot}
F. M{\'e}moli,
\emph{Gromov--Wasserstein distances and the metric approach to object matching},
Found. Comput. Math., 11:417--487, 2011.

\bibitem{Neklyudov2023Action}
K. Neklyudov, R. Brekelmans, D. Severo, and A. Makhzani,
\emph{Action matching: Learning stochastic dynamics from samples},
in: Proceedings of the 40th International Conference on Machine
Learning, PMLR 202, pp. 25858--25889, 2023.

\bibitem{Neklyudov2024WLF}
K. Neklyudov, R. Brekelmans, A. Tong, L. Atanackovic,
Q. Liu, and A. Makhzani,
\emph{A computational framework for solving Wasserstein Lagrangian
flows},
in: Proceedings of the 41st International Conference on Machine
Learning, PMLR 235, 2024.

\bibitem{Pariset2023UDSB}
M. Pariset, Y.-P. Hsieh, C. Bunne, A. Krause, and V. De Bortoli,
\emph{Unbalanced diffusion Schr\"odinger bridge},
arXiv:2306.09099, 2023.

\bibitem{Pavon2021DataDrivenSB}
M. Pavon, G. Trigila, and E. G. Tabak,
\emph{The data-driven Schr\"odinger bridge},
Commun. Pure Appl. Math., 74:1545--1573, 2021.

\bibitem{Peluchetti2025BM2}
S. Peluchetti,
\emph{BM$^2$: Coupled Schr\"odinger bridge matching},
Trans. Mach. Learn. Res., 2025.

\bibitem{Peng2026MUSTFM}
Q. Peng, L. Chen, and P. Zhou,
\emph{Multiscale supervised unbalanced optimal transport flow
matching},
arXiv:2605.16529, 2026.

\bibitem{Peng2026WFRFM}
Q. Peng, Z. Wang, J. Ying, Y. Sun, Q. Nie, L. Zhang,
T. Li, and P. Zhou,
\emph{WFR-FM: Simulation-free dynamic unbalanced optimal transport},
in: International Conference on Learning Representations, 2026.

\bibitem{Petrovic2025CurlyFM}
K. Petrovi\'c, L. Atanackovic, V. Moro, K. Kapu\'sniak,
\.I. \.I. Ceylan, M. Bronstein, A. J. Bose, and A. Tong,
\emph{Curly flow matching for learning non-gradient field dynamics},
Adv. Neural Inform. Process. Syst., 2025.

\bibitem{Qiu2017Monocle2}
X. Qiu et al.,
\emph{Reversed graph embedding resolves complex single-cell
trajectories},
Nat. Methods, 14:979--982, 2017.

\bibitem{dynamo}
X. Qiu, Y. Zhang, et al.,
\emph{Mapping transcriptomic vector fields of single cells},
Cell, 185:690--711, 2022.

\bibitem{Rathod2025ContextFlow}
S. S. Rathod, F. Ceccarelli, S. B. Holden, P. Li\`o,
X. Zhang, and J. Tanevski,
\emph{ContextFlow: Context-aware flow matching for trajectory inference
from spatial omics data},
arXiv:2510.02952, 2025.

\bibitem{Rathod2026SplineFlow}
S. S. Rathod, P. Li\`o, and X. Zhang,
\emph{SplineFlow: Flow matching for dynamical systems with B-spline
interpolants},
arXiv:2601.23072, 2026.

\bibitem{Richter2026Review}
T. Richter, W. Wang, A. Palma, and F. J. Theis,
\emph{Generative models of cell dynamics: From neural ODEs to flow
matching},
Commun. Biol., 9:352, 2026.

\bibitem{Rohbeck2025MMFM}
M. Rohbeck, C. Bunne, E. De Brouwer, J.-C. H\"utter,
A. Biton, K. Y. Chen, A. Regev, and R. Lopez,
\emph{Modeling complex system dynamics with flow matching across time
and conditions},
in: International Conference on Learning Representations, 2025.

\bibitem{Saelens2019Benchmark}
W. Saelens, R. Cannoodt, H. Todorov, and Y. Saeys,
\emph{A comparison of single-cell trajectory inference methods},
Nat. Biotechnol., 37:547--554, 2019.

\bibitem{Schiebinger2019}
G. Schiebinger et al.,
\emph{Optimal-transport analysis of single-cell gene expression
identifies developmental trajectories in reprogramming},
Cell, 176:928--943, 2019.

\bibitem{Setty2019Palantir}
M. Setty et al.,
\emph{Characterization of cell fate probabilities in single-cell data
with Palantir},
Nat. Biotechnol., 37:451--460, 2019.

\bibitem{Sha2024TIGON}
Y. Sha, Y. Qiu, P. Zhou, and Q. Nie,
\emph{Reconstructing growth and dynamic trajectories from single-cell
transcriptomics data},
Nat. Mach. Intell., 6:25--39, 2024.

\bibitem{Shen2025MMRefine}
Y. Shen, R. Berlinghieri, and T. Broderick,
\emph{Multi-marginal Schr\"odinger bridges with iterative reference
refinement},
in: Proceedings of the 28th International Conference on Artificial
Intelligence and Statistics, PMLR 258, pp. 3817--3825, 2025.

\bibitem{Shi2023DSBM}
Y. Shi, V. De Bortoli, A. Campbell, and A. Doucet,
\emph{Diffusion Schr\"odinger bridge matching},
Adv. Neural Inform. Process. Syst., 36:62183--62223, 2023.

\bibitem{Street2018Slingshot}
K. Street et al.,
\emph{Slingshot: Cell lineage and pseudotime inference for single-cell
transcriptomics},
BMC Genomics, 19:477, 2018.

\bibitem{Sun2025VarRUOT}
Y. Sun, Z. Zhang, Z. Wang, T. Li, and P. Zhou,
\emph{Variational regularized unbalanced optimal transport:
Single network, least action},
Adv. Neural Inform. Process. Syst., 2025.

\bibitem{Theodoropoulos2025MomentumSB}
P. Theodoropoulos, A. D. Saravanos, E. A. Theodorou,
and G.-H. Liu,
\emph{Momentum multi-marginal Schr\"odinger bridge matching},
Adv. Neural Inform. Process. Syst., 2025.

\bibitem{Tong2020TrajectoryNet}
A. Tong, J. Huang, G. Wolf, D. van Dijk, and S. Krishnaswamy,
\emph{TrajectoryNet: A dynamic optimal transport network for modeling
cellular dynamics},
in: Proceedings of the 37th International Conference on Machine
Learning, PMLR 119, pp. 9526--9536, 2020.

\bibitem{Tong2024OTCFM}
A. Tong, K. Fatras, N. Malkin, G. Huguet, Y. Zhang,
J. Rector-Brooks, G. Wolf, and Y. Bengio,
\emph{Improving and generalizing flow-based generative models with
minibatch optimal transport},
Trans. Mach. Learn. Res., 2024.

\bibitem{Tong2024SF2M}
A. Tong, N. Malkin, K. Fatras, L. Atanackovic, Y. Zhang,
G. Huguet, G. Wolf, and Y. Bengio,
\emph{Simulation-free Schr\"odinger bridges via score and flow
matching},
in: Proceedings of the 27th International Conference on Artificial
Intelligence and Statistics, PMLR 238, pp. 1279--1287, 2024.

\bibitem{Trapnell2014Monocle}
C. Trapnell et al.,
\emph{The dynamics and regulators of cell fate decisions are revealed
by pseudotemporal ordering of single cells},
Nat. Biotechnol., 32:381--386, 2014.

\bibitem{FGWOT}
T. Vayer, L. Chapel, R. Flamary, R. Tavenard, and N. Courty,
\emph{Fused Gromov--Wasserstein distance for structured objects},
Algorithms, 13(9):212, 2020.

\bibitem{Wang2025VGFM}
D. Wang, Y. Jiang, Z. Zhang, X. Gu, P. Zhou, and J. Sun,
\emph{Joint velocity-growth flow matching for single-cell dynamics
modeling},
Adv. Neural Inform. Process. Syst., 2025.

\bibitem{Wang2026WFRMFM}
X. Wang, R. Wang, Q. Peng, P. Zhou, and T. Li,
\emph{WFR-MFM: One-step inference for dynamic unbalanced optimal
transport},
arXiv:2601.20606, 2026.

\bibitem{QOT}
R. Wang and Z. Zhang,
\emph{Quadratic-form optimal transport},
Math. Program., 2025.

\bibitem{Wolf2019PAGA}
F. A. Wolf et al.,
\emph{PAGA: Graph abstraction reconciles clustering with trajectory
inference through a topology preserving map of single cells},
Genome Biol., 20:59, 2019.

\bibitem{Yeo2021PRESCIENT}
G. H. T. Yeo, S. D. Saksena, and D. K. Gifford,
\emph{Generative modeling of single-cell time series with PRESCIENT
enables prediction of cell trajectories with interventions},
Nat. Commun., 12:3222, 2021.

\bibitem{Ying2026USB}
J. Ying, Y. Wang, B. Yang, P. Zhou, and L. Zhang,
\emph{Beyond continuity: Simulation-free reconstruction of discrete
branching dynamics from single-cell snapshots},
in: Proceedings of the 43rd International Conference on Machine
Learning, PMLR 306, 2026.

\bibitem{Ying2026SUDO}
J. Ying, Y. Wang, B. Yang, P. Zhou, and L. Zhang,
\emph{Simulation-free unbalanced dynamic optimal transport with general growth penalty},
in Advances in Neural Information Processing Systems (NeurIPS), 2026.

\bibitem{Ying2026DynamicGW}
J. Ying, Z. Zeng, P. Zhou, and L. Zhang,
\emph{Dynamic generalized Gromov--Wasserstein optimal transport},
arXiv preprint arXiv:2609.20008, 2026.

\bibitem{Ying2026WFRDFM}
J. Ying, X. Wang, P. Zhou, and L. Zhang,
\emph{Wasserstein-Fisher-Rao reconstruction of discrete space population dynamics},
arXiv preprint arXiv:2611.33923, 2026.

\bibitem{Zhang2024FBSDE}
K. Zhang, J. Zhu, D. Kong, and Z. Zhang,
\emph{Modeling single-cell trajectory using forward-backward
stochastic differential equations},
PLoS Comput. Biol., 20:e1012015, 2024.

\bibitem{Zhang2024scNODE}
J. Zhang, E. Larschan, J. Bigness, and R. Singh,
\emph{scNODE: Generative model for temporal single-cell transcriptomic
data prediction},
Bioinformatics, 40:ii146--ii154, 2024.

\bibitem{Zhang2025CytoBridge}
Z. Zhang, Z. Wang, Y. Sun, T. Li, and P. Zhou,
\emph{Modeling cell dynamics and interactions with unbalanced
mean-field Schr\"odinger bridge},
Adv. Neural Inform. Process. Syst., 2025.

\bibitem{Zhang2025DeepRUOT}
Z. Zhang, T. Li, and P. Zhou,
\emph{Learning stochastic dynamics from snapshots through regularized
unbalanced optimal transport},
in: International Conference on Learning Representations, 2025.

\bibitem{Zhang2026stDGMReview}
Z. Zhang, Z. Wang, Y. Sun, J. Shen, Q. Peng, T. Li, and P. Zhou,
\emph{Deciphering cell-fate trajectories using spatiotemporal
single-cell transcriptomic data},
npj Syst. Biol. Appl., 12:2, 2026.

\bibitem{ZhangStumpf2025mvOU}
S. Y. Zhang and M. P. H. Stumpf,
\emph{Learning non-equilibrium diffusions with Schr\"odinger bridges:
From exactly solvable to simulation-free},
Adv. Neural Inform. Process. Syst., 2025.

\bibitem{lu2026koopcell}
W. Lu, Y. Zhang, K. Zhou, C. Ge, W. Lin, and Q. Zhu,
\emph{KoopCell: Koopman-based generative model for learning
single-cell dynamics from distribution snapshots},
arXiv preprint arXiv:2609.33350, 2026.

\bibitem{zhao2026delay}
B. Zhao, X. Zhang, Y. Dong, X. Lu, W. Lin, and Q. Zhu,
\emph{Delay flow matching},
in: International Conference on Learning Representations (ICLR), 2026.

\end{FirstAuthorBibliography}

\end{document}